%% file: main.tex
\documentclass[11pt,a4paper]{article}
\newcommand{\mytitle}{Medvedev Logic Is Not the Unique Structurally Complete\texorpdfstring{\\}{ }Intermediate Logic with the Disjunction Property}
\input{preamble.tex}

\title{\bfseries\mytitle}
\author{Jiaxi Feng \& Hexuan Zhang}
\date{}

\begin{document}
\maketitle

\input{sections/abstract.tex}

\section{Introduction}\label{sec:intro}
\input{sections/sec01.tex}

\section{Preliminaries}\label{sec:prelim}
\input{sections/sec02.tex}

\section{The Main Results}\label{sec:main}
\input{sections/sec03.tex}

\section{A Proper Sublogic of Medvedev Logic}\label{sec:start}
\input{sections/sec04.tex}

\section{Representing Points by Substitutions}\label{sec:represent}
\input{sections/sec05.tex}

\section{Admissible Rules and the Disjunction Property}\label{sec:plus}
\input{sections/sec06.tex}

\section{Passing from \texorpdfstring{$K^+$ to $K$}{K+ to K}}\label{sec:reflection}
\input{sections/sec07.tex}

\section{The Description of a Formula}\label{sec:describe}
\input{sections/sec08.tex}

\section{Two Evaluations on One Frame}\label{sec:checks}
\input{sections/sec09.tex}

\section{The Separating Formula}\label{sec:diagonal}
\input{sections/sec10.tex}

\section{Consequences}\label{sec:consequences}
\input{sections/sec11.tex}

\Needspace{24\baselineskip}
\section*{Statement of AI Use}\label{sec:ai}
Our sole purpose in sharing this draft is to promote a better understanding of the problem and its solution.
We will not seek journal publication until both we and the wider research community have a thorough understanding of the key ideas behind the proof.
We assume responsibility for the correctness of the results but claim no credit for the ideas contributed by the AI models.

In recent months, we have worked on Friedman's Problem~41 with several generations of OpenAI's GPT models.
Earlier in the investigation, GPT-6.3~Astra found the construction that settled the original problem \parencite{FengZhang}.
The case of intermediate logics remained open.

Until recently, the models had focused mainly on proving uniqueness.
On several occasions, we paused the search and asked GPT-6.3~Astra to review our earlier attempts and explain where each had stalled.
Comparing these reports, we noticed a recurring difficulty.
We could often satisfy the required conditions separately, but it remained unclear how to satisfy them all on a single finite simplex.
We decided it was time to change course.
GPT-6.3~Astra then found a proof of nonuniqueness using a self-referential program.
The present proof carries out the diagonal construction directly on finite formula trees.

We believe that the history of the investigation matters as much as the result itself.
In \textit{Human Guidance and the Development of the Proof}, we describe where the models' earlier attempts failed, why we changed direction, and how our exchanges with the models led to the proof.
To make this process transparent, we have made this account and the underlying research notes available in our \href{https://github.com/Jiaxi-Feng/MedUniq}{MedUniq~repository}.
The account appears as \href{https://github.com/Jiaxi-Feng/MedUniq/blob/main/02_Review/Research-History.md}{\mbox{\nolinkurl{02_Review/Research-History.md}}}, and the notes are organized by approach.

\Needspace{20\baselineskip}
\printbibliography
\end{document}

%% file: preamble.tex
\usepackage[T1]{fontenc}
\usepackage{amsmath,amsthm,amssymb}
\usepackage{newtxtext,newtxmath}
\usepackage{anyfontsize}
\usepackage{microtype}
\usepackage[margin=28mm,top=25mm,bottom=26mm,headheight=14pt]{geometry}
\usepackage[indent=0pt,skip=0.3\baselineskip plus 1pt minus 1pt]{parskip}
\usepackage{needspace,etoolbox}
\usepackage{booktabs,array,enumitem}
\setlist[enumerate]{label=(\arabic*),leftmargin=1.9em,itemsep=2pt,topsep=3pt}
\setlist[itemize]{leftmargin=1.6em,itemsep=2pt,topsep=3pt}
\usepackage{tikz}
\usetikzlibrary{arrows.meta,calc,positioning,fit,backgrounds,shapes.geometric}
\definecolor{diagramblue}{rgb}{0.14,0.34,0.54}
\definecolor{diagramrust}{rgb}{0.62,0.28,0.11}
\tikzset{
    point/.style={circle,fill=black,inner sep=1.6pt},
    cover/.style={draw=black!72,line width=.52pt},
    chain/.style={-{Stealth[length=3.7pt]},semithick,draw=diagramblue},
    accent/.style={draw=diagramblue,fill=diagramblue!6,rounded corners=2pt},
    every picture/.style={font=\small}
}

\usepackage[backend=biber,style=numeric,sorting=nyt,giveninits=true,maxbibnames=6]{biblatex}
\usepackage{xurl}
\usepackage[pdfusetitle,colorlinks=true,linkcolor=blue!45!black,citecolor=blue!45!black,urlcolor=blue!45!black]{hyperref}
\hypersetup{pdftitle={\mytitle},pdfsubject={The Friedman uniqueness problem}}

\makeatletter
\renewcommand{\@maketitle}{%
    \begin{center}
        \begin{minipage}{\linewidth}
            \centering
            {\LARGE\@title\par}
            \ifx\@author\@empty\else
                \vspace{.7em}{\large\@author\par}
            \fi
            \ifx\@date\@empty\else\vspace{.65em}{\@date\par}\fi
        \end{minipage}
    \end{center}
    \vspace{.6em}}
\makeatother

\newtheorem{theorem}{Theorem}[section]
\newtheorem{lemma}[theorem]{Lemma}
\newtheorem{proposition}[theorem]{Proposition}
\newtheorem{corollary}[theorem]{Corollary}
\theoremstyle{definition}
\newtheorem{definition}[theorem]{Definition}
\newtheorem{example}[theorem]{Example}

\BeforeBeginEnvironment{theorem}{\Needspace{6\baselineskip}}
\BeforeBeginEnvironment{lemma}{\Needspace{6\baselineskip}}
\BeforeBeginEnvironment{proposition}{\Needspace{6\baselineskip}}
\BeforeBeginEnvironment{corollary}{\Needspace{5\baselineskip}}
\BeforeBeginEnvironment{definition}{\Needspace{6\baselineskip}}

\newcommand{\IPC}{\mathsf{IPC}}
\newcommand{\CPC}{\mathsf{CPC}}
\newcommand{\Med}{\mathsf{Med}}
\newcommand{\Rect}{\mathsf{Rect}}
\newcommand{\Lang}{\mathcal L}
\newcommand{\Prop}{\mathrm{Prop}}
\newcommand{\M}{\mathfrak M}
\newcommand{\D}{\mathcal D}
\newcommand{\Adm}{\mathcal A}
\newcommand{\up}{\mathord{\uparrow}}
\newcommand{\forces}{\Vdash}
\newcommand{\fails}{\nVdash}
\newcommand{\val}[2]{\llbracket #2\rrbracket^{#1}}
\newcommand{\Tr}{\mathsf T}
\newcommand{\Desc}{\mathsf Q}
\newcommand{\Req}{\mathsf R}
\newcommand{\Bits}{\mathcal B}
\newcommand{\Cols}{\mathcal I}
\newcommand{\Eq}{\mathsf{Eq}}
\newcommand{\Op}{\mathsf{Op}}
\newcommand{\Out}{\mathsf{Out}}
\newcommand{\Tag}{\mathsf{Tag}}
\newcommand{\Ord}{\mathsf{ord}}
\newcommand{\Rel}{\mathsf{Rel}}
\newcommand{\marktest}{\mathsf N}
\newcommand{\Flt}{\mathsf W}
\newcommand{\blk}[1]{\langle\!\langle #1\rangle\!\rangle}
\newcommand{\fflag}{\mathsf f}
\newcommand{\sgl}{\mathsf s}
\newcommand{\regg}{\mathsf g}
\newcommand{\regl}{\mathsf l}
\newcommand{\regu}{\mathsf u}
\newcommand{\regk}{\mathsf k}

\usepackage{fancyhdr}

%% file: sections/abstract.tex
\begin{abstract}
    Medvedev logic is structurally complete and has the disjunction property.
    Prucnal proved that every intermediate logic with these two properties is contained in Medvedev logic.
    We show that the inclusion can be strict.
    This settles the Friedman uniqueness problem for intermediate logics.

    Our \hyperref[sec:ai]{\textit{Statement of AI Use}} describes how we worked with AI to find the proof and links to our research archive.
\end{abstract}

%% file: sections/sec01.tex
An \textit{intermediate logic} contains all intuitionistic theorems and only classical tautologies.
It must be closed under modus ponens and uniform substitution.
Both intuitionistic and classical propositional logic count as intermediate logics.

Fix an intermediate logic.
A \textit{uniform substitution} $\sigma$ assigns a formula to each propositional letter.
Write $\sigma P$ for the result of making these replacements throughout $P$.
If $P\to Q$ is a theorem, so is $\sigma P\to\sigma Q$.
Whenever $\sigma P$ is also a theorem, modus ponens gives $\sigma Q$.

Conversely, suppose that every substitution making $P$ a theorem also makes $Q$ a theorem.
We then call the rule from $P$ to $Q$ \textit{admissible}.
Must $P\to Q$ itself be a theorem?
The logic is \textit{structurally complete} if the answer is yes for every such rule.

A logic has the \textit{disjunction property} if, whenever $P\vee Q$ is a theorem, at least one disjunct is a theorem.
Classical logic lacks this property, since it proves $p\vee\neg p$ without proving either $p$ or $\neg p$.

One intermediate logic with both properties is \textit{Medvedev logic}.
In the models we describe in Section~\ref{sec:prelim}, a state of information is a finite nonempty set of possibilities.
As we gain information, we may pass to any nonempty subset.

Prucnal proved that every structurally complete intermediate logic with the disjunction property is contained in Medvedev logic \parencite[Corollary~4 and Theorem~2]{Prucnal}.
Can the inclusion be strict?
This is the \textit{Friedman uniqueness problem} \parencite[Problem~6.5]{AlmeidaKnudstorp}.
We answer it by constructing a strictly weaker intermediate logic with both properties.

The restriction to intermediate logics matters here.
In Problem~41, Friedman prescribed four conditions on a set of propositional formulas \parencite[p.~118]{Friedman}.
For intermediate logics they reduce to the two conditions above \parencite[pp.~69--70]{Wojtylak}.

In earlier work we could prescribe which propositional letters belonged to a solution of Problem~41 \parencite[Theorem~3.1]{FengZhang}.
Any nonempty set of letters would do.
An intermediate logic cannot contain even one letter $p$.
Otherwise we could substitute the always false formula $\bot$ for $p$ and obtain $\bot$ as a theorem.

In fact, Wojtylak proved that any two intermediate logics with the required properties agree on every formula containing at most one propositional letter \parencite[p.~77]{Wojtylak}.
To distinguish two such logics we must therefore use at least two letters.

\Needspace{5\baselineskip}
The definition of structural completeness suggests a construction.
We start with an intermediate logic strictly below Medvedev logic that has the disjunction property.
In one step we add $P\to Q$ as an axiom for every admissible rule from $P$ to $Q$.
The enlarged logic may have new admissible rules, so we repeat the procedure.
Once a step adds nothing, the logic is structurally complete.

\Needspace{5\baselineskip}
There are two difficulties.
First, adding axioms might make a disjunction provable without making either disjunct provable.
Suppose neither $P$ nor $Q$ is provable in the enlarged logic.
We combine a model refuting $P$ and a model refuting $Q$ into one refuting $P\vee Q$.
The combined model must still satisfy all the new axioms.
To verify this, we use the \textit{strong union axiom} studied by Chen \parencite{Chen} to combine substitutions from the two models.

Second, the construction might eventually give all of Medvedev logic.
A theorem left out at one stage may enter at the next.
Even if each stage leaves out some theorem, the union of the stages could contain them all.
We construct a \textit{single} theorem of Medvedev logic that is absent at the outset and remains absent at every step.
It is then absent from the union as well.

\Needspace{6\baselineskip}
The construction gives two results.
First, we obtain a structurally complete intermediate logic with the disjunction property strictly between intuitionistic logic and Medvedev logic (Theorem~\ref{thm:main}).
Second, we may start with any intermediate logic strictly below Medvedev logic that has the disjunction property and contains the strong union axiom (Theorem~\ref{thm:extension}).

The proof separates the preservation of the disjunction property from the construction of the omitted formula.
Section~\ref{sec:prelim} gives the preliminaries, and Section~\ref{sec:main} reduces the two theorems to three assertions.
Section~\ref{sec:start} supplies a starting logic.
Sections~\ref{sec:represent} and~\ref{sec:plus} show that the disjunction property survives each step.
Section~\ref{sec:reflection} relates the theorems of two successive stages.
Sections~\ref{sec:describe}--\ref{sec:diagonal} use this relation to construct the formula omitted at every stage.
Section~\ref{sec:consequences} treats recovery from extensions, finite tests and finite countermodels.

%% file: sections/sec02.tex
We shall use two ways of testing formulas, by substitution and by truth in ordered models.

\subsection{Logics and Rules}

We shall see why one premise suffices in the test for structural completeness.

Let $\Prop$ be a countably infinite set of propositional letters.
The set $\Lang$ of formulas is generated from these letters and $\bot$ by the binary connectives $\wedge,\vee,\to$.
We abbreviate $P\to\bot$ by $\neg P$, $\bot\to\bot$ by $\top$, and $(P\to Q)\wedge(Q\to P)$ by $P\leftrightarrow Q$.
For a finite conjunction or disjunction we fix an order and a bracketing.
The empty conjunction is $\top$ and the empty disjunction is $\bot$.

A map from $\Prop$ to $\Lang$ determines a \textit{substitution} $\sigma$.
Extend the map to formulas by fixing $\bot$ and putting $\sigma(P\circ Q)=\sigma P\circ\sigma Q$ for each binary connective $\circ$.
All replacements are simultaneous.
For example, if $\sigma p=p\vee q$ and $\sigma q=\bot$, then $\sigma(p\to q)=(p\vee q)\to\bot$.
We write $\sigma\Gamma$ for the set of images of the members of $\Gamma$.

Write $\IPC$ and $\CPC$ for the sets of theorems of intuitionistic and classical propositional logic, respectively.
A set $K\subseteq\Lang$ is an \textit{intermediate logic} precisely when
$$\IPC\subseteq K\subseteq\CPC$$
and $K$ is closed under the following two rules.
\begin{itemize}
    \item
    \textit{Modus ponens.} If $P\in K$ and $P\to Q\in K$, then $Q\in K$.
    \item
    \textit{Substitution.} If $P\in K$, then $\sigma P\in K$ for every substitution $\sigma$.
\end{itemize}
For intermediate logics $K\subseteq L$, we call $K$ a \textit{sublogic} of $L$ and $L$ an \textit{extension} of $K$.
The sublogic is \textit{proper} if $L$ has a theorem outside $K$.

For deductions from hypotheses we need a more general notion.
A \textit{theory} is any set of formulas containing $\IPC$ and closed under modus ponens.
For example, the intuitionistic consequences of the hypothesis $p$ form a theory.
It contains $p$ but omits $\bot$, since a classical valuation can make $p$ true.
Thus, it is neither contained in $\CPC$ nor closed under substitution.

A theory has the \textit{disjunction property} (DP) if it contains $P\vee Q$ only when it contains $P$ or $Q$.

For rules with finitely many premises and one conclusion we distinguish two tests.

\begin{definition}\label{def:rules}
    Let $K$ be an intermediate logic, $\Gamma$ a finite set of formulas and $Q$ a formula.
    The rule from $\Gamma$ to $Q$ is
    \begin{itemize}
        \item
        \textit{admissible} in $K$ if $\sigma\Gamma\subseteq K$ implies $\sigma Q\in K$ for every substitution $\sigma$,
        \item
        \textit{derivable} in $K$ if $Q$ follows from $\Gamma\cup K$ by modus ponens.
    \end{itemize}
    The logic $K$ is \textit{structurally complete} (SC) if every rule admissible in $K$ is derivable in $K$.
\end{definition}

We can replace $\Gamma$ by the single premise $P=\bigwedge\Gamma$.
Indeed, $\sigma\Gamma\subseteq K$ iff $\sigma P\in K$.
Also, by the deduction theorem, $Q$ follows from $\Gamma\cup K$ iff $P\to Q\in K$.
Here we take the members of $K$ as axioms and use the extra hypotheses only with modus ponens.
Thus, structural completeness amounts to the following condition for every $P,Q\in\Lang$.
\begin{equation}\label{eq:sc}
    \bigl[\forall\sigma\,(\sigma P\in K\Rightarrow\sigma Q\in K)\bigr]
    \ \Longrightarrow\ (P\to Q)\in K.
\end{equation}
As we saw in the introduction, the reverse implication holds in every intermediate logic.

We can now read off Friedman's four conditions \parencite[Problem~41]{Friedman}.
An intermediate logic $K$ automatically omits $\bot$ and contains $P\wedge Q$ iff it contains both $P$ and $Q$.
The corresponding biconditional for disjunction amounts to DP, since disjunction introduction holds in $K$.
The condition for implication is \eqref{eq:sc} together with its converse, so it amounts to SC.

\subsection{Kripke Models and Medvedev Frames}

In a Kripke model, truth at a point can depend on the points above it.
For implication, one counterexample above the point suffices for failure there.

A \textit{frame} is a nonempty partially ordered set $(X,\le)$.
We also write $X$ for the frame.
The \textit{successors} of $x$ are the members of $\up x:=\{y\in X\mid x\le y\}$.
In particular, $x$ is its own successor.
A \textit{root} is a least point, and a frame with a root is \textit{rooted}.
An \textit{upset} contains all successors of each of its members.
The order on $\up x$ inherited from $X$ is the \textit{subframe generated by $x$}.

A \textit{valuation} $v$ on $X$ assigns an upset to each letter.
The pair $(X,v)$ is a \textit{Kripke model}.
We write $x\forces_v P$ if $P$ is true at $x$ and $x\fails_v P$ otherwise.
We omit the subscript when the valuation is clear and say that $x$ \textit{omits} $P$ if $x\fails P$.
For letters we put $x\forces_v p$ iff $x\in v(p)$, and $\bot$ is false everywhere.
Conjunction and disjunction are evaluated at $x$ in the usual way.
For implication we put
$$x\forces_v P\to Q\iff\forall y\ge x\,(y\forces_v P\Rightarrow y\forces_v Q).$$
Thus, $x\fails_v P\to Q$ iff some $y\ge x$ forces $P$ and omits $Q$.
We call such a $y$ a \textit{witness} to failure of the implication at $x$.
In particular, $x\forces_v\neg P$ iff no successor of $x$ forces $P$.
Failure of $P$ at $x$ alone need not give $\neg P$ there.

The \textit{truth set} $\val{v}{P}:=\{x\in X\mid x\forces_v P\}$ is an upset.
This follows by induction on $P$.
For implication, a successor of $x$ has only successors that are already successors of $x$.
We call this property of truth sets \textit{persistence}.
A frame \textit{validates} $P$ if $P$ is true at every point under every valuation.
A \textit{refutation} of $P$ specifies a valuation and a point at which $P$ fails.
The \textit{logic of a class of frames} consists of the formulas valid on every frame in the class.

Consider a finite nonempty set $V$ of possibilities.
At first all of them are open.
As more information becomes available, we pass from a nonempty set of possibilities to a nonempty subset.
In the resulting frame the order of succession is reverse inclusion.

\begin{definition}[Medvedev frame]\label{def:simplex}
    For a finite nonempty set $V$ let
    $$\M_V:=\bigl(\{U\subseteq V\mid U\ne\varnothing\},\supseteq\bigr).$$
    We call $\M_V$ a \textit{simplex}, the elements of $V$ its \textit{vertices}, and the points of $\M_V$ its \textit{teams}.
    \textit{Medvedev logic} $\Med$ is the logic of all these frames.
\end{definition}

The root is the full team $V$.
By persistence, it suffices to test validity there under all valuations.
The successors of $U$ are its nonempty subteams, so the subframe it generates is $\M_U$.
We measure the size of a simplex by its number of vertices.
For instance, two vertices give three points.

\Needspace{10\baselineskip}
\begin{example}\label{ex:two}
    In $\M_{\{a,b\}}$ let $p$ hold only at $\{a\}$.
    The singleton $\{b\}$ forces $\neg p$, since it has no successor forcing $p$.
    The root omits $p$ but has a successor forcing $p$.
    Hence, it omits $\neg p$ as well.
    In the diagram successors are drawn above their predecessors.
    \input{pictures/two.tex}
\end{example}

On any frame, $x\forces\neg\neg P$ means that each successor of $x$ has a further successor forcing $P$.
In a simplex every team has a singleton successor, and a singleton is its only successor.
Consequently,
$$U\forces\neg\neg P\iff\{a\}\forces P\text{ for every }a\in U.$$
For instance, the root in Example~\ref{ex:two} forces $\neg\neg(p\vee\neg p)$ although it omits $p\vee\neg p$.

A substitution changes the value of each letter to the truth set of a formula.
We can also change frames by pulling a valuation back along a map.
To preserve implication in both directions we must account for every successor of the image point.

A map $f:X\to Y$ is a \textit{bounded morphism} if $f[\up x]=\up f(x)$ for each $x\in X$.
Equivalently, $f$ is increasing and for every $z\ge f(x)$ there is a $y\ge x$ with $f(y)=z$.

\begin{lemma}\label{lem:transfer}
    \begin{enumerate}
        \item
        For a valuation $v$ on $X$ put $v^\sigma(p):=\val{v}{\sigma p}$.
        Then $\val{v^\sigma}{P}=\val{v}{\sigma P}$.
        \item
        Let $f:X\to Y$ be a bounded morphism and $w$ a valuation on $Y$.
        For $v(p):=f^{-1}[w(p)]$ we have $x\forces_v P$ iff $f(x)\forces_w P$.
    \end{enumerate}
\end{lemma}

\begin{proof}
    Both assertions follow by induction on $P$.
    In (1) the two valuations are on the same frame, so we apply the induction hypotheses at the same successors.
    In (2) the inverse images are upsets because $f$ is increasing.
    For implication we have
    \begin{align*}
        x\fails_v A\to B
        &\iff \exists y\in\up x\,(f(y)\forces_w A\ \text{and}\ f(y)\fails_w B)\\
        &\iff \exists z\in\up f(x)\,(z\forces_w A\ \text{and}\ z\fails_w B)\\
        &\iff f(x)\fails_w A\to B.
        \qedhere
    \end{align*}
\end{proof}

In particular, the inclusion of $\up x$ in $X$ is bounded.
Restricting a model to this subframe preserves truth at all its points.
If $f$ is onto, any refutation on $Y$ pulls back to one on $X$.
Hence, validity passes from $X$ to $Y$.

Every simplex validates $\IPC$ by intuitionistic soundness, and validity is preserved by modus ponens.
Part (1) gives closure under substitution.
On the one-vertex simplex forcing is classical truth.
Thus, $\IPC\subseteq\Med\subseteq\CPC$ and $\Med$ is an intermediate logic.

\subsection{Prime Theories}

The formulas true at a point form a theory.
Such a theory can fail to be closed under substitution, as the point $\{a\}$ in Example~\ref{ex:two} shows.
It contains $p$ and omits $\bot$.
We shall also need the converse construction, in which suitable theories themselves serve as points.

A theory is \textit{prime} if it omits $\bot$ and has DP.
For an intermediate logic $K$ let $X_K$ be the frame of prime theories extending $K$, ordered by inclusion.
In the \textit{canonical model} on $X_K$ the letter $p$ holds at $x$ iff $p\in x$.
If $K$ has DP, then $K$ itself is the root.

For a theory $x$ write $x[P]$ for the least theory containing $x$ and $P$.
By the deduction theorem, $x[P]=\{A\in\Lang\mid(P\to A)\in x\}$.
Thus, if $P\to Q\notin x$, the theory $x[P]$ omits $Q$.
For the truth lemma we need to extend $x[P]$ to a prime theory still omitting $Q$.
Later we shall have to omit several formulas at once.

\begin{lemma}[Separation and the truth lemma]\label{lem:prime}
    \begin{enumerate}
        \item
        Suppose $D$ contains $\bot$ and is closed under binary disjunction.
        Every theory disjoint from $D$ has a prime extension disjoint from $D$.
        \item
        In the canonical model on $X_K$ we have $x\forces P$ iff $P\in x$.
        In particular, every $B\notin K$ fails somewhere in this model.
    \end{enumerate}
\end{lemma}

\begin{proof}
    \textup{(1)}
    Let $x$ be a theory disjoint from $D$.
    The union of a nonempty chain of extensions disjoint from $D$ is again such a theory.
    By Zorn's lemma choose a maximal one, say $y$.
    It omits $\bot$.
    If $P,Q\notin y$, then both $y[P]$ and $y[Q]$ meet $D$.
    Choose $A,B\in D$ with $P\to A,Q\to B\in y$.
    Intuitionistic reasoning gives $(P\vee Q)\to(A\vee B)\in y$.
    Since $A\vee B\in D$, we have $P\vee Q\notin y$.
    This proves primality.

    \textup{(2)}
    Use induction on $P$.
    The valuation handles letters, and primality handles $\bot$ and disjunction.
    The conjunction clause holds in every theory.
    If $A\to B\in x$, every extension of $x$ containing $A$ contains $B$, as required by the induction hypotheses.

    If $A\to B\notin x$, then $x[A]$ omits $B$.
    Put $D_B:=\{C\in\Lang\mid(C\to B)\in\IPC\}$.
    A theory omitting $B$ is disjoint from $D_B$, which contains $\bot$ and is closed under disjunction.
    By (1) some prime $y\supseteq x[A]$ omits $B$.
    By induction, $y$ witnesses the failure of $A\to B$ at $x$.
    Applying (1) directly to $K$ and $D_B$ when $B\notin K$ proves the last assertion.
\end{proof}

In particular, if $K$ has DP, the canonical root refutes every formula outside $K$ at once.

%% file: pictures/two.tex
\begin{center}
    \begin{tikzpicture}[x=1cm,y=1cm]
        \draw[cover] (-1.35,1) -- (0,0) -- (1.35,1);
        \node[point,label=left:{$\{a\}$},label=above:{\color{diagramblue}$p$}] at (-1.35,1) {};
        \node[point,label=right:{$\{b\}$},label=above:{\color{diagramblue}$\neg p$}] at (1.35,1) {};
        \node[point,label=below:{$\{a,b\}$}] at (0,0) {};
        \node[anchor=west,align=left] at (2.75,.54) {$\{a\},\{b\}\forces p\vee\neg p$\\[4pt]$\{a,b\}\fails p\vee\neg p$};
    \end{tikzpicture}
\end{center}

%% file: sections/sec03.tex
Our first theorem shows that the inclusion in $\Med$ given by Prucnal's theorem can be strict.

\begin{theorem}[Main theorem]\label{thm:main}
    There is a structurally complete intermediate logic $H_*$ with the disjunction property such that
    $$\IPC\subsetneq H_*\subsetneq\Med\subsetneq\CPC.$$
\end{theorem}

We shall obtain $H_*$ by extending a logic with DP.
To see which additional axiom will be useful, suppose that $P\to R$ and $Q\to S$ both fail at a point.
Choose a successor forcing $P$ and omitting $R$, and a successor forcing $Q$ and omitting $S$.
A common predecessor of these two witnesses must omit $R\vee S$.
We seek such a predecessor above the original point, with one more property.
Wherever $P$ becomes impossible, $Q$ should hold, and wherever $Q$ becomes impossible, $P$ should hold.
The two requirements are expressed by $\neg P\to Q$ and $\neg Q\to P$.

The \textit{strong union axiom} studied by Chen \parencite{Chen} expresses the resulting implication
\begin{equation}\label{eq:su}
    \bigl(((\neg P\to Q)\wedge(\neg Q\to P))\to(R\vee S)\bigr)
    \to\bigl((P\to R)\vee(Q\to S)\bigr).
\end{equation}
Indeed, a common predecessor as above, lying above the original point, witnesses failure of the antecedent whenever the consequent fails.
Let $\D$ be the class of intermediate logics with DP containing all instances of \eqref{eq:su}.

\begin{theorem}[Extension theorem]\label{thm:extension}
    If $K\in\D$ and $K\subsetneq\Med$, there is a structurally complete logic $H(K)\in\D$ such that
    $$K\subseteq H(K)\subsetneq\Med.$$
\end{theorem}

If $K$ is already structurally complete, we may take $H(K)=K$.

\subsection{Admissible Rules and Extensions}

We describe one step of the construction.
For an intermediate logic $K$ put
$$\Adm(K):=\{P\to Q\mid\forall\sigma\,(\sigma P\in K\Rightarrow\sigma Q\in K)\}.$$
We test admissibility in $K$ and then take $K^+$ to be the least intermediate logic containing $\Adm(K)$.

To see that $K^+$ exists, it suffices to show that $\CPC$ contains $\Adm(K)$.
If a classical valuation refutes $P\to Q$, replace each true letter by $\top$ and each false letter by $\bot$.
By induction on formulas, the resulting $\sigma P$ is intuitionistically equivalent to $\top$ and $\sigma Q$ to $\bot$.
Hence, $\sigma P\in K$ and $\sigma Q\notin K$.
This excludes $P\to Q$ from $\Adm(K)$.
We can therefore take the intersection of all intermediate logics containing $\Adm(K)$.

For $P\in K$ every substitution sends $P$ into $K$, so $\top\to P\in\Adm(K)$.
By modus ponens, $K\subseteq K^+$.
Now \eqref{eq:sc} says exactly that $K$ is structurally complete iff $K=K^+$.

Three assertions suffice for both theorems.
\begin{enumerate}[label=(\Roman*),leftmargin=2.3em]
    \item
    There are $K_0\in\D$ and $B_*\in\Med\setminus K_0$.
    \item
    For each $K\in\D$ we have $K\subseteq\Med$ and $K^+\in\D$.
    \item
    For each $B\in\Med$ there is a formula $F_B\in\Med$ with $B$ as a conjunct such that, for every $K\in\D$,
    \begin{equation}\label{eq:omit}
        F_B\in K^+\ \Longrightarrow\ F_B\in K.
    \end{equation}
\end{enumerate}
The order of the quantifiers in (III) is important.
Once we have chosen $B$, the same $F_B$ works for all the logics that occur in the construction.

\begin{proof}[Proof of Theorems~\ref{thm:main} and~\ref{thm:extension} assuming \textup{(I)--(III)}]
    We prove the extension theorem first.
    Given $K\in\D$ strictly below $\Med$, choose $B\in\Med\setminus K$.
    Since $B$ is a conjunct of $F_B$, we have $F_B\notin K$.

    Starting with $L_0:=K$, define $L_\alpha$ for the countable ordinals by transfinite recursion.
    \begin{itemize}
        \item
        At a successor stage put $L_{\alpha+1}:=L_\alpha^+$.
        \item
        At a nonzero limit stage put $L_\lambda:=\bigcup_{\alpha<\lambda}L_\alpha$.
    \end{itemize}
    We show by induction that the sequence is increasing and that each stage belongs to $\D$ and omits $F_B$.
    At a successor stage we have $L_\alpha\subseteq L_\alpha^+$ by construction and $L_\alpha^+\in\D$ by (II).
    If $F_B$ belonged to $L_\alpha^+$, then \eqref{eq:omit} would put it in $L_\alpha$.

    At a limit stage, the two premises of any application of modus ponens in the union already belong to a common earlier stage.
    A disjunction in the union belongs to some stage, where one of its disjuncts belongs as well.
    Closure under substitution, the strong union axiom and the omission of $F_B$ pass directly to the union.
    The bounds $\IPC$ and $\CPC$ are preserved throughout.

    Some countable ordinal $\alpha$ satisfies $L_{\alpha+1}=L_\alpha$.
    Otherwise, fix an enumeration of $\Lang$ and take the first formula of $L_{\alpha+1}\setminus L_\alpha$ for each countable $\alpha$.
    The sequence is increasing, so these formulas would be pairwise distinct.
    This contradicts the countability of $\Lang$.

    Take $H(K):=L_\alpha$ for the least such $\alpha$.
    Equality with its successor gives structural completeness.
    By (II), $H(K)\subseteq\Med$, and $F_B$ witnesses strict inclusion.

    Now apply the extension theorem to $K_0$ from (I) and put $H_*:=H(K_0)$.
    To separate $H_*$ from $\IPC$, take $P=Q=\neg p$ in \eqref{eq:su}.
    For a negation $G$, the formula $\neg G\to G$ implies $\neg\neg G$ and hence $G$ by triple negation.
    Conversely, $G$ implies $\neg G\to G$.
    Thus, the indicated instance of \eqref{eq:su} gives the \textit{Kreisel--Putnam axiom}
    \begin{equation}\label{eq:kp}
        (\neg p\to(R\vee S))\to((\neg p\to R)\vee(\neg p\to S)).
    \end{equation}

    Take a frame consisting of a root and three incomparable maximal successors.
    Choose distinct letters $p,R,S$ and make each true at a different one of the three successors and nowhere else.
    Exactly the two points forcing $R$ or $S$ force $\neg p$.
    The root therefore forces $\neg p\to(R\vee S)$, but each disjunct of the consequent fails there.
    By soundness, \eqref{eq:kp} is outside $\IPC$.
    Finally, $p\vee\neg p\in\CPC\setminus\Med$ by Example~\ref{ex:two}.
\end{proof}

\subsection{A Single Omitted Formula}

The distinction between one step and a limit stage explains the form of (III).
Suppose we have a translation $\Tr$ sending each formula $A$ to a formula $\Tr(A)$ such that for every $K\in\D$,
\begin{equation}\label{eq:reflection}
    \Tr(A)\in K^+\ \Longrightarrow\ A\in K.
\end{equation}
Starting with $B\notin L_0$, we can infer $\Tr(B)\notin L_1$, then $\Tr(\Tr(B))\notin L_2$, and so on.
This calculation leaves open the possibility that $B$ enters $L_1$, that $\Tr(B)$ enters $L_2$, and that each subsequent formula enters one stage later.
In that case the union at $\omega$ would contain them all.

We shall construct $\Tr$ in Section~\ref{sec:reflection}.
To use it at every stage, we look for a formula $F_B$ such that any logic in $\D$ containing $F_B$ also contains $\Tr(F_B)$.
Applying this requirement to $K^+$ and then using \eqref{eq:reflection} gives
$$F_B\in K^+\ \Longrightarrow\ \Tr(F_B)\in K^+\ \Longrightarrow\ F_B\in K.$$
We must also ensure that $F_B$ belongs to $\Med$.
From a simplex refuting $F_B$ we shall obtain a smaller one refuting $\Tr(F_B)$.
A second construction will give a still smaller simplex refuting $F_B$.
A refutation with the fewest vertices would then be impossible.

%% file: sections/sec04.tex
To prove (I), we need a proper sublogic of $\Med$ with DP and the strong union axiom.
We construct a class of frames closed under an operation that gives DP.
A seven-point frame in the class will separate its logic from $\Med$.

\subsection{The Connected Product}

Example~\ref{ex:two} suggests a way to combine two refutations.
There $p$ fails at one singleton and $\neg p$ at the other.
The common predecessor refutes their disjunction.
We want to keep two given models intact and place a common predecessor below any chosen pair of points.

First consider two simplices on disjoint vertex sets $U$ and $V$.
A team on $U\cup V$ lies entirely in one set or meets both.
If it meets both, the two intersections determine it.
On passing to a subteam we may shrink either intersection or discard one of them altogether.
The same alternatives make sense for arbitrary frames.
We follow Chen, who traces this construction to G.~C.~Meloni \parencite[pp.~14--15, Definition~13 of the preprint]{Chen}.

\begin{definition}\label{def:product}
    The \textit{connected product} $X\odot Y$ of two frames has domain $X\sqcup Y\sqcup(X\times Y)$.
    We call points in the first two summands \textit{pure} and pairs \textit{mixed}.
    A pure point has its original successors.
    The successors of a mixed point are given by
    $$\up(x,y)=(\up x)\sqcup(\up y)\sqcup(\up x\times\up y).$$
\end{definition}

These clauses define a partial order.
Each coordinate can only increase or be discarded.
In particular, each pure part contains all successors of its points.
For disjoint finite nonempty $U,V$ our description of teams gives an isomorphism
\begin{equation}\label{eq:prod}
    \M_U\odot\M_V\cong\M_{U\cup V},\qquad (A,B)\longmapsto A\cup B,
\end{equation}
which fixes the pure teams.

Suppose $P$ fails at $x$ in a model on $X$ and $Q$ fails at $y$ in a model on $Y$.
Keep the two valuations on the pure parts and make every letter false at every mixed point.
This valuation is persistent.
By Lemma~\ref{lem:transfer}(2), $P$ still fails at $x$ and $Q$ still fails at $y$.
Since $(x,y)\le x,y$, neither disjunct can hold at $(x,y)$.
Thus, the logic of any class of frames closed under $\odot$ up to isomorphism has DP.
In particular, \eqref{eq:prod} gives DP for $\Med$.

\subsection{The Strong Union Condition}

In a simplex the common predecessor sought in Section~\ref{sec:main} has a simple description.
Two teams have a common successor exactly when they intersect.
A nonempty subset of $y\cup z$ disjoint from $y$ must be contained in $z$.
Likewise, one disjoint from $z$ must be contained in $y$.

On an arbitrary frame call $t,y$ \textit{incompatible}, written $t\perp y$, if $\up t\cap\up y=\varnothing$.
We use the following form of Chen's \textit{strong union condition}.
Whenever $x\le y,z$, there is a $w$ with $x\le w\le y,z$ such that for every $t\ge w$,
\begin{equation}\label{eq:frame}
    t\perp y\ \Longrightarrow\ z\le t,\qquad
    t\perp z\ \Longrightarrow\ y\le t.
\end{equation}
In a simplex we may take $w=y\cup z$, since $x$ contains both teams.
In particular, the logic of all frames satisfying \eqref{eq:frame} is contained in $\Med$.

\Needspace{9\baselineskip}
\begin{lemma}\label{lem:starter}
    The logic $K_0$ of all frames satisfying \eqref{eq:frame} belongs to $\D$.
\end{lemma}

\begin{proof}
    We follow Chen's proofs of the frame correspondence and the product construction \parencite[Theorem~1, Lemma~19 and Theorem~4 in the preprint PDF]{Chen}.

    \textit{The axiom.}
    Suppose the consequent of \eqref{eq:su} fails at $x$.
    Take $y\ge x$ forcing $P$ and omitting $R$, and $z\ge x$ forcing $Q$ and omitting $S$.
    Choose $w$ as in \eqref{eq:frame}.
    If a point $t\ge w$ forces $\neg P$, it cannot have a common successor with $y$, since $P$ persists above $y$.
    Thus, $t\ge z$ and $t\forces Q$.
    This proves $w\forces\neg P\to Q$.
    Interchanging the two witnesses gives $w\forces\neg Q\to P$.
    Since $w\le y,z$, it omits $R\vee S$.
    Hence, the antecedent of \eqref{eq:su} fails at $x$.
    The argument applies at every point, proving validity.

    \textit{The product.}
    Suppose $X$ and $Y$ satisfy \eqref{eq:frame}.
    Regard a pure point of $X\odot Y$ as having just one coordinate.
    Two points have a common successor iff they share a coordinate in which their values have a common successor.
    Indeed, a shared coordinate of this kind gives a pure common successor, and any common successor must retain at least one coordinate.

    Given $x\le y,z$, retain in $w$ exactly the coordinates present in at least one of $y,z$.
    In a coordinate shared by $y,z$, choose a witness to \eqref{eq:frame} in that factor above the corresponding value of $x$.
    In a coordinate present in just one point take its value there.
    By construction, $x\le w\le y,z$.

    Suppose $t\ge w$ and $t\perp y$.
    A coordinate of $w$ taken from $y$ alone cannot remain in $t$, since its value in $t$ would be above that in $y$.
    In a shared coordinate retained by $t$, its value is incompatible with that of $y$.
    By \eqref{eq:frame} in the factor, it lies above the value of $z$.
    In a coordinate taken from $z$ alone the same inequality holds by construction.
    Thus, every coordinate of $t$ occurs in $z$ and has increased or stayed fixed.
    This says exactly that $t\ge z$.
    The other implication follows by symmetry.

    Closure under the product gives DP.
    As a logic of frames, $K_0$ contains $\IPC$ and is closed under modus ponens and substitution.
    The one-point frame satisfies \eqref{eq:frame}, so $K_0\subseteq\CPC$.
\end{proof}

\subsection{A Seven-Point Frame}

A bounded image of a simplex validates $\Med$ by Lemma~\ref{lem:transfer}(2).
To separate $K_0$ from $\Med$, we therefore need a frame satisfying \eqref{eq:frame} onto which no simplex maps boundedly.

\Needspace{18\baselineskip}
The two orders below illustrate the obstruction.
In each, $v$ has just two strict successors, the maxima $a,b$.
On the other side, $z$ lies below two incomparable points $z_1,z_2$.
For each of $z,z_1,z_2$, its only common predecessor with $v$ is the root.
These features survive the deletion of $s,u$ on the left, giving the seven-point frame $D$ on the right.
We draw only covering pairs.
\input{pictures/seven.tex}

In each order the only incompatible points are $a,b$.
If $y=z$ in \eqref{eq:frame}, take $w=y$.
If $y\ne z$, take $w=x$.
Indeed, if $t\perp y$, then $y$ is one of the two maxima and $t$ is the other.
The latter lies above every point except $y$, in particular above $z$.
The second implication follows in the same way.
Thus, both frames satisfy \eqref{eq:frame}.

Now suppose a bounded morphism sends a team $U$ to the root.
We can shrink $U$ until no proper subteam maps to the root.
Consider two points whose only common predecessor is the root.
Choose a preimage of each inside $U$.
Their union must map to the root and hence equal $U$.
A small preimage on one side therefore leaves very few possible preimages on the other.

\Needspace{11\baselineskip}
\begin{lemma}\label{lem:bound}
    Let $f:\M_V\to P$ be a bounded morphism onto a frame with root $r$.
    Choose $U$ minimal under inclusion with $f(U)=r$ and fix $\varnothing\ne E\subsetneq U$.
    Let $Q$ be a nonempty subset of $P\setminus\{r\}$ such that the only common predecessor of $p$ and $f(E)$ is $r$ for each $p\in Q$.

    Every team $T\subseteq U$ with $f(T)\in Q$ has the form
    $$T=(U\setminus E)\cup A,\qquad A\subsetneq E.$$
    With the induced orders, the restriction of $f$ to these teams is a bounded morphism onto $Q$.
    In particular, $|Q|\le 2^{|E|}-1$.
\end{lemma}

\begin{proof}
    Since $f(T\cup E)\le f(T),f(E)$, we have $f(T\cup E)=r$.
    Minimality gives $T\cup E=U$, while $f(T)\ne r$ gives $T\ne U$.
    Thus, $T$ contains $U\setminus E$ and $A=T\cap E$ is a proper subset of $E$.

    Boundedness at $U$ gives a preimage of every member of $Q$ inside $U$.
    If $q\in Q$ and $f(T)\le q$, boundedness at $T$ gives a subteam with image $q$.
    This subteam still lies in the restricted domain.
    The bound follows by counting the possible sets $A$.
\end{proof}

In our two frames we can take a two-element team for $E$.
There are then exactly three possible preimages left for the three points on the other side.
Their order will be decisive.

\begin{lemma}\label{lem:seven}
    No bounded morphism from a simplex to either order in the diagram takes the root of the simplex to $r$.
\end{lemma}

\begin{proof}
    Such a map $f$ would be onto by boundedness at the root.
    Choose $U$ as in Lemma~\ref{lem:bound} and take a subteam of $U$ with image $v$.
    Within it take subteams with images $a$ and $b$ and shrink each to a singleton.
    Their images remain $a$ and $b$ by maximality, so the two singletons are distinct.
    Their union $E=\{i,j\}$ satisfies $v\le f(E)\le a,b$.
    The only strict successors of $v$ are $a,b$, so $f(E)=v$.

    Put $Q:=\{z,z_1,z_2\}$ and $C:=U\setminus E$.
    By Lemma~\ref{lem:bound}, the only possible preimages of members of $Q$ inside $U$ are $C$, $C\cup\{i\}$ and $C\cup\{j\}$.
    Surjectivity onto $Q$ requires all three.
    In reverse inclusion $C$ lies above the other two teams.
    Hence, $f(C)$ would be a greatest point of $Q$, whereas $z_1,z_2$ are incomparable maxima of $Q$.
\end{proof}

\subsection{A Formula for the Seven-Point Frame}

To separate $K_0$ from $\Med$ we must express the obstruction by a formula.
We use the idea of a Jankov--de Jongh characteristic formula \parencite[cf.][Remark~2.2]{AlmeidaKnudstorp}.
The following construction uses two letters per point.

Let $P$ be a finite frame with root $r$.
Think of $f$ as assigning a label in $P$ to each point of a generated subframe.
The points labelled $p$ need not form an upset, so we cannot in general name them by one letter.
The two conditions $p\le f(t)$ and $f(t)\nleq p$ are each persistent if $f$ is increasing.
Use distinct letters $Y_p,N_p$ for them.
Then $f(t)=p$ amounts to $t\forces Y_p$ and $t\fails N_p$.

To ensure that every point has a label, consider the set $S$ of indices $p$ for which $N_p$ holds there.
Some $Y_q$ with $q\notin S$ must hold.
Since we do not know $S$ in advance, put
$$\Delta_0:=\bigwedge_{S\subseteq P}\left(\bigwedge_{p\in S}N_p\to\bigvee_{q\in P\setminus S}Y_q\right).$$
Two further requirements concern the order.
If $p\nleq q$, a point forcing $Y_p$ must force $N_q$.
If $p\le q$, a point labelled $p$ must have a successor labelled $q$.
The latter demand says that $Y_q\to N_q$ must fail at a point forcing $Y_p$ and omitting $N_p$.
Accordingly, put
$$\Delta_{pq}:=\begin{cases}
    (Y_p\wedge(Y_q\to N_q))\to N_p &\text{if }p\le q,\\
    Y_p\to N_q &\text{if }p\nleq q.
\end{cases}$$
Let $\Delta:=\Delta_0\wedge\bigwedge_{p,q\in P}\Delta_{pq}$ and $B_P:=\Delta\to N_r$.

\begin{lemma}\label{lem:diagram}
    A frame $X$ refutes $B_P$ under some valuation iff some $\up x$ in $X$ admits a bounded morphism onto $P$.
\end{lemma}

\begin{proof}
    $(\Rightarrow)$
    Choose $x$ with $x\forces\Delta$ and $x\fails N_r$.
    For $t\ge x$ take $S=\{p\in P\mid t\forces N_p\}$ in $\Delta_0$.
    We obtain $q\notin S$ with $t\forces Y_q$, so $t$ has a label.
    The clauses for $p\nleq q$ give
    $$t\forces Y_p\ \text{and}\ t\fails N_q\ \Longrightarrow\ p\le q.$$
    Two labels at $t$ would therefore be below each other and hence equal.
    Write $f(t)$ for the unique label.
    If $t\le t'$, then $Y_{f(t)}$ persists to $t'$, where $N_{f(t')}$ fails.
    Thus, $f(t)\le f(t')$.
    At $x$ the failure of $N_r$ gives $f(x)\le r$, so $f(x)=r$.

    Suppose $f(t)=p\le q$.
    Since $t\forces Y_p$ and $t\fails N_p$, the clause $\Delta_{pq}$ gives $t\fails Y_q\to N_q$.
    Some successor of $t$ therefore has label $q$.
    This proves boundedness and, at $x$, surjectivity.

    $(\Leftarrow)$
    Given a bounded surjection $f:\up x\to P$, we have $f(x)=r$.
    For each $p\in P$ put
    \begin{itemize}
        \item
        $v(Y_p):=\{t\in\up x\mid p\le f(t)\}$,
        \item
        $v(N_p):=\{t\in\up x\mid f(t)\nleq p\}$.
    \end{itemize}
    These are upsets in $X$ since $f$ is increasing and $\up x$ is an upset.
    At any $t\ge x$, if the antecedent in the clause of $\Delta_0$ for $S$ holds, then $f(t)\notin S$.
    The disjunct $Y_{f(t)}$ therefore suffices.
    For $p\nleq q$, $p\le f(t)$ implies $f(t)\nleq q$.
    For $p\le q$, if $t\forces Y_p$ and $t\fails N_p$, then $f(t)=p$.
    A successor with image $q$ witnesses $t\fails Y_q\to N_q$.
    Hence, $x\forces\Delta$ and $x\fails N_r$.
\end{proof}

In particular, a finite rooted frame $P$ validates $\Med$ iff some simplex maps boundedly onto $P$.
One direction follows from Lemma~\ref{lem:transfer}(2).
For the other, the identity on $P$ gives a refutation of $B_P$ by Lemma~\ref{lem:diagram}.
If $P$ validates $\Med$, then $B_P\notin\Med$, so a simplex refutes $B_P$.
Apply Lemma~\ref{lem:diagram} again and recall that every generated subframe of the form $\up U$ is itself a simplex.

\begin{corollary}\label{cor:separator}
    $B_*:=B_D$ belongs to $\Med\setminus K_0$.
\end{corollary}

\begin{proof}
    By Lemmas~\ref{lem:seven} and~\ref{lem:diagram}, no simplex refutes $B_D$.
    The identity on $D$ gives a refutation, and $D$ satisfies \eqref{eq:frame}.
\end{proof}

The logic $K_0$ and the formula $B_*$ prove (I).

%% file: pictures/seven.tex
\begin{center}
    \begin{tikzpicture}[x=.95cm,y=.80cm]
        \begin{scope}
            \coordinate (r) at (0,0);
            \coordinate (s) at (-.72,.9);
            \coordinate (z) at (1.3,.9);
            \coordinate (z1) at (.64,1.82);
            \coordinate (z2) at (1.96,1.82);
            \coordinate (v) at (-1.45,2.76);
            \coordinate (u) at (.86,2.76);
            \coordinate (a) at (-1.45,4);
            \coordinate (b) at (.86,4);
            \draw[cover] (r)--(s)--(v) (s)--(u) (r)--(z)--(z1)--(u) (z)--(z2)--(u);
            \foreach \p in {a,b}{\draw[cover] (v)--(\p)--(u);}
            \foreach \p/\pos/\name in {r/below/r,v/left/v,z/right/z,z1/below left/z_1,z2/right/z_2,a/above/a,b/above/b}
                \node[point,label=\pos:$\name$] at (\p) {};
            \foreach \p/\pos in {s/left,u/right}
                \node[point,fill=diagramrust,label={[text=diagramrust]\pos:$\p$}] at (\p) {};
        \end{scope}
        \draw[chain] (2.95,2)--node[above,text=diagramblue]{delete $s,u$} (5.1,2);
        \begin{scope}[xshift=7.7cm]
            \coordinate (r) at (0,0);
            \coordinate (v) at (-1.8,2.52);
            \coordinate (z) at (.91,1.25);
            \coordinate (z1) at (0,2.52);
            \coordinate (z2) at (1.8,2.52);
            \coordinate (a) at (-1.44,4);
            \coordinate (b) at (1.44,4);
            \draw[cover] (r)--(v) (r)--(z)--(z1) (z)--(z2);
            \foreach \p in {v,z1,z2}{\draw[cover] (a)--(\p)--(b);}
            \foreach \p/\pos/\name in {r/below/r,v/left/v,z/right/z,z1/left/z_1,z2/right/z_2,a/above/a,b/above/b}
                \node[point,label=\pos:$\name$] at (\p) {};
            \node[anchor=west] at (1.75,.38) {$D$};
        \end{scope}
    \end{tikzpicture}
\end{center}

%% file: sections/sec05.tex
A point forcing $P$ and omitting $Q$ witnesses failure of $P\to Q$.
To show that the rule from $P$ to $Q$ is inadmissible in $K$, we need a substitution $\sigma$ with $\sigma P\in K$ and $\sigma Q\notin K$.
Thus, we would like to reproduce the two truth values at the point by testing membership in $K$.
When we form products, several such tests will have to use the same substitution.

\begin{definition}\label{def:rep}
    A point $x$ of a model $(X,v)$ is \textit{represented over $K$} if for each finite $\Gamma\subseteq\Lang$ there is a substitution $\sigma$ such that
    \begin{equation}\label{eq:rep}
        x\forces_v A\iff\sigma A\in K\qquad(A\in\Gamma).
    \end{equation}
\end{definition}

The substitution may depend on $\Gamma$, but it must work for the entire list.
A represented point forces every $A\in K$, since $\sigma A\in K$ for all $\sigma$.
Two changes of model preserve representation.
\begin{itemize}
    \item
    Representation depends only on the formulas true at the point.
    Thus, it passes between corresponding points when we pull a valuation back along a bounded morphism.
    \item
    If $x$ is represented under $v$, it remains represented under $v^\tau$.
    Indeed, match $\tau\Gamma$ under $v$ by $\sigma$ and use $\sigma\circ\tau$ for $\Gamma$ under $v^\tau$, by Lemma~\ref{lem:transfer}(1).
\end{itemize}

Fix $K\in\D$ throughout this section.
The root of the canonical model on $X_K$ is represented over $K$ by the identity.
Every one-point model is represented by replacing true letters by $\top$ and false letters by $\bot$.

Consider the two singleton models in Example~\ref{ex:two}.
We can replace $p$ by $\top$ at $\{a\}$ and by $\bot$ at $\{b\}$.
Their pair, the root of the simplex, forces neither $p$ nor $\neg p$.
To represent the root on the list $p,\neg p,p\vee\neg p$, try replacing $p$ by $\neg u$.
Neither $\neg u$ nor $\neg\neg u$ belongs to $K$, since neither is classically valid.
Their disjunction is outside $K$ by DP.
Thus, this one substitution works for the whole list.

Our aim is to combine substitutions at two represented points into a substitution at their pair.
We use the two negations to split the canonical model and reduce truth at a pair to tests in the separate factors.

\subsection{Two Restrictions of a Prime Theory}

Suppose we add a negation $G$ to a prime theory $x\in X_K$.
If $x[G]$ omits $\bot$, it too is prime.
Indeed, the Kreisel--Putnam axiom \eqref{eq:kp} belongs to $K$ by the derivation in Section~\ref{sec:main}.
Using it and the primality of $x$, we obtain
\begin{align*}
    A\vee B\in x[G]
    &\ \Longrightarrow\ (G\to(A\vee B))\in x\\
    &\ \Longrightarrow\ ((G\to A)\vee(G\to B))\in x\\
    &\ \Longrightarrow\ A\in x[G]\ \text{or}\ B\in x[G].
\end{align*}
Consequently, whenever $G$ holds at any successor of $x$, there is a least such successor, namely $x[G]$.

For a formula $D$ put $I:=\neg D$ and $C:=\neg\neg D$.
For $G\in\{I,C\}$ we call $x[G]$ an \textit{available restriction} if $\bot\notin x[G]$.
If $x[I]$ is unavailable, then $\neg I=C\in x$.
If $x[C]$ is unavailable, then $\neg C\in x$, so $I\in x$ by triple negation.
Thus, at least one restriction is available.
If just one is available, it is $x$ itself.
For a letter $D=u$, both are available at $K$, since $K$ contains neither $\neg u$ nor $\neg\neg u$.

When $x[G]$ is available, the deduction theorem and the truth lemma give
\begin{equation}\label{eq:read}
    x\forces G\to A\iff x[G]\forces A.
\end{equation}
Otherwise $x\forces G\to A$ for every $A$.
We can therefore test a formula at either restriction by an implication at $x$.

Points with two restrictions suggest pairs, and those with just one suggest pure points.
For this correspondence to give a bounded morphism, we must be able to extend the two restrictions independently.
The following proof uses the strong union axiom for precisely this step.

\begin{lemma}\label{lem:restrictions}
    Suppose both restrictions are available at $K$.
    Send $x\in X_K$ to $(x[I],x[C])$ if both restrictions are available at $x$, and to its unique available restriction otherwise.
    This defines a bounded surjection
    $$\rho:X_K\longrightarrow(\up K[I])\odot(\up K[C]).$$
\end{lemma}

\begin{proof}
    An unavailable restriction remains unavailable at every successor.
    Each restriction that remains available can only increase.
    Hence, $\rho$ is increasing.
    For a pure successor $y\supseteq x[I]$ on the left we have $y\supseteq x$ and $\rho(y)=y$ since $I\in y$.
    A pure successor on the right is treated in the same way.

    Now suppose $y\supseteq x[I]$ and $z\supseteq x[C]$ are prime.
    We need a prime $w\supseteq x$ with $w[I]=y$ and $w[C]=z$.
    To force the inclusions $y\subseteq w[I]$ and $z\subseteq w[C]$, let $T$ be the theory generated by $x$ together with
    \begin{itemize}
        \item
        $I\to A$ for every $A\in y$,
        \item
        $C\to B$ for every $B\in z$.
    \end{itemize}
    The reverse inclusions will follow if we can keep $w$ inside $y\cap z$, since $I\in y$ and $C\in z$.

    A prime $w\subseteq y\cap z$ must omit $R\vee S$ whenever $R\notin y$ and $S\notin z$.
    It must also omit every formula intuitionistically implying such a disjunction.
    To apply Lemma~\ref{lem:prime}(1), put
    $$\mathcal U:=\{F\in\Lang\mid\exists R\notin y\ \exists S\notin z\ ((F\to(R\vee S))\in\IPC)\}.$$
    This set contains $\bot$ and is closed under disjunction.
    Indeed, for two members combine their witnesses on the left into $R_1\vee R_2\notin y$ by primality, and likewise on the right into $S_1\vee S_2\notin z$.

    Suppose $T$ meets $\mathcal U$.
    A derivation of a member of the intersection uses only finitely many added implications.
    Conjoin the consequents on each side, using $\top$ for an empty conjunction.
    Since $(I\to A_1)\wedge(I\to A_2)$ is equivalent to $I\to(A_1\wedge A_2)$, and likewise for $C$, the deduction theorem gives
    $$\bigl((I\to A)\wedge(C\to B)\bigr)\to(R\vee S)\in x$$
    for some $A\in y$, $B\in z$, $R\notin y$ and $S\notin z$.

    To apply \eqref{eq:su}, put $P:=I\wedge A\in y$ and $Q:=C\wedge B\in z$.
    Under the assumption $I$, we have $\neg Q$, so $\neg Q\to P$ gives $A$.
    Under $C$, we have $\neg P$, so $\neg P\to Q$ gives $B$.
    Thus, intuitionistic logic proves
    $$\bigl((\neg P\to Q)\wedge(\neg Q\to P)\bigr)\to\bigl((I\to A)\wedge(C\to B)\bigr).$$
    Composing the two implications and applying \eqref{eq:su} puts $(P\to R)\vee(Q\to S)$ in $x$.
    By primality, one disjunct belongs to $x$.
    The first would put $R$ in $y$ because $x\subseteq y$ and $P\in y$.
    The second would put $S$ in $z$.
    Both are impossible.

    By Lemma~\ref{lem:prime}(1), $T$ has a prime extension $w$ disjoint from $\mathcal U$.
    Taking $S=\bot$ in the definition of $\mathcal U$ shows that $w\subseteq y$, and taking $R=\bot$ shows that $w\subseteq z$.
    Hence, $w[I]=y$ and $w[C]=z$, as required.
    Finally, $\rho(K)=(K[I],K[C])$ is the root, so boundedness gives surjectivity.
\end{proof}

\subsection{Truth at a Pair}

We next reduce the evaluation of a formula at $(x,y)$ to finitely many tests at $x$ and at $y$.
This will let us apply \eqref{eq:rep} separately in each factor.
A condition of the form $x\forces A$ and $y\forces B$ defines a rectangle in $X\times Y$.
We allow a finite union of such rectangles for each letter.

More precisely, start with models on $X$ and $Y$.
For each letter $p$ choose formulas $L_p,R_p$ and a finite list of pairs $(A_{pi},B_{pi})$.
On pure $X$ give $p$ the truth set of $L_p$, and on pure $Y$ give it the truth set of $R_p$.
At mixed points put
\begin{equation}\label{eq:mixed}
    (x,y)\forces p
    \iff x\forces L_p,\quad y\forces R_p,\quad
    \exists i\,(x\forces A_{pi}\ \text{and}\ y\forces B_{pi}).
\end{equation}
All three tests on the right are made in the original models and must hold together.
The first two ensure persistence when one coordinate is discarded.
An empty list makes $p$ false at every mixed point, as in the proof of DP in Section~\ref{sec:start}.

\begin{lemma}\label{lem:rectangles}
    Under \eqref{eq:mixed}, the mixed truth set of every formula is a finite union of rectangles.
    Each side of a rectangle is the truth set of a formula in one factor.
    These formulas depend only on the formula being evaluated and the choices in \eqref{eq:mixed}.
\end{lemma}

\begin{proof}
    The pure truth sets are obtained by replacing each $p$ by $L_p$ or by $R_p$.
    For mixed truth sets we proceed by induction.
    For $p$ use the pairs $L_p\wedge A_{pi},R_p\wedge B_{pi}$.
    For $\bot$ take the empty union.
    Disjunction takes unions, and the intersection of two rectangles is obtained by intersecting their corresponding sides.
    This handles conjunction as well.

    Suppose the mixed truth sets of $P$ and $Q$ are $\bigcup_i a_i\times b_i$ and $\bigcup_{j=1}^m c_j\times d_j$, respectively.
    We use the same symbol for a side and its defining formula.
    For $P\to Q$ we must first test the two pure implications at $x$ and $y$.
    These account for all pure successors.

    A mixed successor witnessing failure of the implication must lie in some $a_i\times b_i$ and miss every $c_j\times d_j$.
    For each $j$ it can miss that rectangle on the left or on the right.
    Let $J$ list the rectangles to be missed on the left.
    There is no such counterexample iff for every $i$ and $J\subseteq\{1,\ldots,m\}$ we have
    \begin{equation}\label{eq:rectangles}
        x\forces a_i\to\bigvee_{j\in J}c_j
        \quad\text{or}\quad
        y\forces b_i\to\bigvee_{j\in\{1,\ldots,m\}\setminus J}d_j.
    \end{equation}

    Indeed, if both tests fail, take witnesses $x'\ge x$ and $y'\ge y$.
    The pair lies in $a_i\times b_i$.
    For $j\in J$ it misses $c_j$ on the left, and for $j\notin J$ it misses $d_j$ on the right.
    Hence, it forces $P$ and omits $Q$.
    Conversely, given such a pair, choose $i$ with $(x',y')\in a_i\times b_i$ and put $J=\{j\mid x'\fails c_j\}$.
    Then $y'\fails d_j$ for each $j\notin J$, so both tests fail.

    Each alternative in \eqref{eq:rectangles} restricts one coordinate and leaves the other unrestricted.
    The unrestricted side is defined by $\top$.
    Distributing the finite intersections over the unions gives rectangles whose defining formulas are independent of the particular models.
\end{proof}

We can now choose one substitution for the tests on the left and another for the tests on the right.
The remaining task is to express both choices by a single substitution at the canonical root.

\begin{lemma}[Product lemma]\label{lem:product}
    Suppose $x$ and $y$ in the two original models are represented over $K$.
    Under every valuation of the form \eqref{eq:mixed}, the pair $(x,y)$ is represented over $K$.
\end{lemma}

\begin{proof}
    Fix a finite $\Gamma$.
    Lemma~\ref{lem:rectangles} supplies finite lists of formulas to test at $x$ and $y$.
    Choose substitutions $\sigma,\tau$ representing the two points on these respective lists.
    Choose a letter $u$ absent from $\Gamma$ and from all the substituted tests.
    Put $I=\neg u$ and $C=\neg\neg u$.
    For any $H$ in which $u$ does not occur,
    $$(I\to H)\in K\iff H\in K\iff(C\to H)\in K.$$
    For the implications toward the middle, substitute $\bot$ or $\top$ for $u$, respectively.
    The reverse implications hold by intuitionistic logic.

    Let $v$ be the canonical valuation.
    On $\up K[I]$ use $v^\sigma$, and on $\up K[C]$ use $v^\tau$.
    For a left test $H$, truth at the first root under the new valuation is equivalent by \eqref{eq:read} to $(I\to\sigma H)\in K$.
    This is equivalent to $\sigma H\in K$, hence to $x\forces H$ in the original model.
    The same argument works for the right tests at $y$.
    Use these valuations in \eqref{eq:mixed} on the connected product.
    By Lemma~\ref{lem:rectangles}, its root agrees with $(x,y)$ on $\Gamma$.

    To pull this product valuation back along $\rho$, we must test the pure values wherever the corresponding restriction exists.
    When both restrictions exist, we must test the list of rectangles as well.
    Define
    $$\lambda p:=(I\to\sigma L_p)\wedge(C\to\tau R_p)\wedge
        \left(I\vee C\vee\bigvee_i\bigl((I\to\sigma A_{pi})\wedge(C\to\tau B_{pi})\bigr)\right).$$
    If just one restriction is available, $I$ or $C$ holds at the point itself.
    The last conjunct is true, and the implication for the unavailable restriction is vacuous.
    The remaining implication gives the pure value by \eqref{eq:read}.
    If both restrictions are available, neither $I$ nor $C$ holds.
    Now \eqref{eq:read} makes the three conjuncts exactly the three tests in \eqref{eq:mixed}.

    Thus, $\lambda$ defines the inverse image of the product valuation.
    Since $\rho$ is bounded and sends the canonical root to the product root, Lemma~\ref{lem:transfer} and the truth lemma give
    \begin{equation*}
        (x,y)\forces A\iff K\forces\lambda A\iff\lambda A\in K\qquad(A\in\Gamma).
        \qedhere
    \end{equation*}
\end{proof}

If $Y$ is finite, we can find the rectangles one column at a time, by fixing the second coordinate.

\begin{corollary}\label{cor:finite}
    Suppose $x$ in $(X,v)$ is represented over $K$, $Y$ is finite and $y$ is represented over $K$ under every valuation on $Y$.
    Let $w$ be a valuation on $X\odot Y$.
    For each letter $p$ suppose that the following sets are truth sets of formulas in $(X,v)$.
    \begin{itemize}
        \item
        The set $w(p)\cap X$ of pure points of $X$ forcing $p$.
        \item
        For each $s\in Y$, the set $U_s:=\{t\in X\mid(t,s)\in w(p)\}$.
    \end{itemize}
    Then $(x,y)$ is represented over $K$ under $w$.
\end{corollary}

\begin{proof}
    Choose an auxiliary valuation on $Y$ naming every upset by a distinct letter.
    In particular, we have names for $w(p)\cap Y$ and each $\up s$.
    By persistence, the mixed part of $w(p)$ is $\bigcup_{s\in Y}U_s\times\up s$.
    Each pair in this union has both pure successors in $w(p)$.
    Thus, the pure tests in \eqref{eq:mixed} leave the union unchanged.
    The product lemma applies.
\end{proof}

%% file: sections/sec06.tex
To prove (II) we first split a simplex into two smaller simplices.
We then use the same product to combine refutations of two formulas outside $K^+$.

\begin{lemma}\label{lem:simplices}
    Let $K\in\D$.
    Every point of every model on a simplex is represented over $K$.
    In particular, $K\subseteq\Med$.
\end{lemma}

\begin{proof}
    The subframe generated by a team $U$ is $\M_U$, so it suffices to consider roots.
    We use induction on the number of vertices.
    A simplex on one vertex has one point, which is represented by substituting truth constants.

    Otherwise split off one vertex and write the simplex as $X\odot Y$ by \eqref{eq:prod}.
    The root of either factor is represented under every valuation by induction.
    On $X$ choose an auxiliary valuation naming every upset by a letter.
    This is possible since $X$ is finite.
    All the sets required in Corollary~\ref{cor:finite} are upsets by persistence, so this valuation names them.
    Corollary~\ref{cor:finite} gives representation at the product root for the original valuation.
    As every represented point forces $K$, each member of $K$ is valid on every simplex.
\end{proof}

A represented point cannot force $P$ and omit $Q$ when $P\to Q\in\Adm(K)$.
For the implication itself to hold at the point, we need to exclude such a counterexample at every successor.
Accordingly, we call a model \textit{good over $K$} if every point in it is represented over $K$.
This condition refers to the given valuation.

\begin{lemma}\label{lem:good}
    Let $K\in\D$.
    A formula belongs to $K^+$ iff it is true throughout every model good over $K$.
    Moreover, $K^+\in\D$.
\end{lemma}

\begin{proof}
    Let $S$ be the set of formulas true throughout every good model.
    We show that $S$ is an intermediate logic containing $\Adm(K)$ and that the canonical model of $K^+$ is good.

    \textit{The inclusion $K^+\subseteq S$.}
    Every represented point forces $K$, so $K\subseteq S$.
    If $P\to Q\notin S$, some point of a good model forces $P$ and omits $Q$.
    Applying \eqref{eq:rep} to $\{P,Q\}$ gives $\sigma P\in K$ and $\sigma Q\notin K$.
    Hence, $P\to Q\notin\Adm(K)$, proving $\Adm(K)\subseteq S$.

    The set $S$ is closed under modus ponens.
    If $(X,v)$ is good, then so is $(X,v^\tau)$ for every substitution $\tau$, by Section~\ref{sec:represent}.
    Lemma~\ref{lem:transfer}(1) therefore gives closure of $S$ under substitution.
    All one-point models are good, so $S\subseteq\CPC$.
    Thus, $S$ is an intermediate logic containing $\Adm(K)$.

    \textit{The inclusion $S\subseteq K^+$.}
    In fact, any point $x$ forcing all of $\Adm(K)$ is represented over $K$.
    Given a finite list $\Gamma$, we encode the entire list of truth values at $x$ in one rule.
    \begin{itemize}
        \item
        Take as premise $P:=\bigwedge\{A\in\Gamma\mid x\forces A\}$.
        \item
        Take as conclusion $Q:=\bigvee\{A\in\Gamma\mid x\fails A\}$.
    \end{itemize}
    The conventions for empty conjunctions and disjunctions ensure $x\forces P$ and $x\fails Q$ even when one list is empty.
    The point $x$ itself refutes $P\to Q$.
    Hence, $P\to Q\notin\Adm(K)$.
    Choose $\sigma$ with $\sigma P\in K$ and $\sigma Q\notin K$.
    Conjunction elimination puts the image of each true member of $\Gamma$ in $K$.
    The image of any false member would put $\sigma Q$ in $K$ by disjunction introduction.
    Thus, $\sigma$ represents $x$ on $\Gamma$.

    By the truth lemma, every point of the canonical model of $K^+$ forces $\Adm(K)$.
    This model is therefore good, and every formula outside $K^+$ fails somewhere in it.
    We conclude that $S=K^+$.

    \textit{The disjunction property.}
    Suppose $P,Q\notin S$.
    Choose good models refuting $P$ at $x$ and $Q$ at $y$, respectively.
    Form their connected product, making every letter false at every mixed point.
    Pure points retain their theories.
    At each mixed point Lemma~\ref{lem:product} applies with $L_p=R_p=p$ and empty lists in \eqref{eq:mixed}.
    Hence, the product model is good, and $(x,y)\fails P\vee Q$.
    This proves DP.
    Since $K\subseteq K^+$, the strong union axiom also belongs to $K^+$.
\end{proof}

This proves (II).
The next lemma shows that the strong union axiom is automatic once we have both SC and DP.

\begin{lemma}\label{lem:su}
    Every structurally complete intermediate logic $H$ with DP belongs to $\D$.
\end{lemma}

\begin{proof}
    Write $U(P,Q):=(\neg P\to Q)\wedge(\neg Q\to P)$.
    By structural completeness it suffices to prove the admissibility of the rule corresponding to \eqref{eq:su}.
    Since $P,Q,R,S$ range over all formulas, we need only prove
    $$U(P,Q)\to(R\vee S)\in H\ \Longrightarrow\ (P\to R)\vee(Q\to S)\in H.$$
    Suppose the premise belongs to $H$ and the conclusion does not.
    Neither disjunct belongs to $H$.
    Applying \eqref{eq:sc} to each gives substitutions $\sigma,\tau$ with
    $$\sigma P\in H,\qquad \sigma R\notin H,\qquad \tau Q\in H,\qquad \tau S\notin H.$$

    A fresh letter lets us combine the two substitutions and recover the four displayed values.
    Choose $u$ absent from the four displayed images and let $I:=\neg u$, $C:=\neg\neg u$.
    For each letter $p$ put
    $$\lambda p:=(I\wedge\sigma p)\vee(C\wedge\tau p).$$
    Under the assumption $I$, intuitionistic logic proves $\lambda p\leftrightarrow\sigma p$.
    Under $C$ it proves $\lambda p\leftrightarrow\tau p$.
    By induction the same equivalences hold for every formula.

    In particular, $I\to\lambda P$ and $C\to\lambda Q$ belong to $H$.
    From $\neg\lambda P$ we obtain $\neg I$, which is $C$, and hence $\lambda Q$.
    From $\neg\lambda Q$ we obtain $\neg C$, hence $I$ and then $\lambda P$.
    Thus, $\lambda U(P,Q)\in H$.

    Applying $\lambda$ to the premise and using modus ponens puts $\lambda R\vee\lambda S$ in $H$.
    By DP, $\lambda R\in H$ or $\lambda S\in H$.
    In the first case substitute $\bot$ for $u$ to obtain $\sigma R\in H$.
    In the second substitute $\top$ for $u$ to obtain $\tau S\in H$.
    Both contradict our choices.
\end{proof}

It follows that the fixed points of $K\mapsto K^+$ in $\D$ are exactly the structurally complete intermediate logics with DP.
As a first example we recover Prucnal's result for $\Med$ \parencite{Prucnal,Wojtylak}.
By Section~\ref{sec:start}, $\Med$ has DP and extends $K_0$, so $\Med\in\D$.
By Lemma~\ref{lem:good}, $\Med^+\in\D$.
Lemma~\ref{lem:simplices} then gives $\Med^+\subseteq\Med$, whence $\Med^+=\Med$.

It remains to prove (III), which will supply a fixed point strictly below $\Med$ when combined with (I) and (II).

%% file: sections/sec07.tex
Fix $K\in\D$ and suppose $A\notin K$.
Our aim is to construct a formula $\Tr(A)$ outside $K^+$.
The canonical root refutes $A$, but we know only that the root is represented over $K$.
By Lemma~\ref{lem:good}, we need a refutation of $\Tr(A)$ in a model in which \textit{every} point is represented.

We shall extend the canonical frame by adding points.
New successors may change the truth of an implication at an old point.
We first explain how to ignore these successors when evaluating $A$.

\subsection{Restricting a Model by a Formula}

Suppose the points we wish to keep are exactly those omitting a formula $E$.
The other points should never provide counterexamples to implications in the calculation of $A$.
We can arrange this by making every translated subformula true wherever $E$ holds.

Define $A^E$ by replacing $\bot$ by $E$ and each letter $p$ by $E\vee p$, leaving the three binary connectives unchanged.
The inserted copies of $E$ are left untouched.
For example, $(\neg p)^E=(E\vee p)\to E$.
A witness to failure of this implication must omit $E$ and force $p$.

\begin{lemma}[Relativization]\label{lem:rel}
    In a model $(X,v)$ let $X'=\{x\in X\mid x\fails E\}$ with the induced order.
    Every point forcing $E$ forces $A^E$.
    If $X'$ is nonempty, then at each of its points $A^E$ holds in the original model iff $A$ holds in the restriction to $X'$.
\end{lemma}

\begin{proof}
    Prove the two assertions together by induction on $A$.
    For letters and $\bot$ they follow from the replacements, and conjunction and disjunction preserve them.
    Suppose $A=P\to Q$.
    Every successor forcing $E$ forces $Q^E$ by induction.
    Thus, no such successor can witness failure of $P^E\to Q^E$.
    At a point forcing $E$ this accounts for all successors by persistence.
    At any other point the remaining successors are exactly those in $X'$, where the induction hypotheses apply to $P$ and $Q$.
\end{proof}

We shall also use a formula $D_p$ to specify the value of a letter $p$ on $X'$.
Replace $p$ by $E\vee D_p$ and give $p$ the truth set $\val{v}{D_p}\cap X'$ in the restricted model.
The same proof applies.
We evaluate $D_p$ \textit{before} restricting its truth set, since its implications may refer to points outside $X'$.

\subsection{A Translation and the Size of a Refutation}

We first work out the translation on a simplex.
Start with $\M_U$ and adjoin a single vertex $*$.
Among the new teams, those of the form $U'\cup\{*\}$ with $\varnothing\ne U'\subseteq U$ form a copy of $\M_U$.
They meet both $U$ and $\{*\}$.
We want $E$ to fail exactly on this copy.

Choose distinct letters $c,d,h$ absent from $A$.
If $c$ holds just at $\{*\}$, then $I:=\neg c$ holds on teams contained in $U$, and $C:=\neg\neg c$ holds just at $\{*\}$.
Thus, $I\vee C$ fails on the desired copy.
For an arbitrary valuation there may be several vertices of the second kind.
To extract a copy of a simplex we shall have to hold the second part of a team fixed while shrinking the first.
We use $d$ for this purpose and put
$$E:=I\vee C\vee(C\to d).$$
A team omitting $E$ meets both classes and contains a subteam forcing $C$ and omitting $d$.
If we shrink the second part to a minimal such witness, further deletions from that part make $E$ true.

A team omitting $A^E$ may force it after we delete some vertices.
We need to retain the failure of $A^E$ when shrinking the second part.
Let
$$Z:=E\vee(I\to h).$$
The failure of $I\to h$ gives a witness in the first part, unaffected by deletions from the second.
At a team forcing $A^E\to Z$, every subteam still omitting $Z$ must omit $A^E$.
To obtain just such a team from a refutation, define
\begin{equation}\label{eq:T}
    \Tr(A):=(A^E\to Z)\to Z.
\end{equation}
In the special case where a root $r$ is the only point omitting $Z$, the definition reduces to
$$r\fails\Tr(A)\iff r\forces A^E\to Z\iff r\fails A^E.$$

\begin{lemma}\label{lem:shrink}
    \begin{enumerate}
        \item
        A refutation of $\Tr(A)$ on a simplex with $n$ vertices gives a refutation of $A$ on a simplex with fewer than $n$ vertices.
        \item
        A refutation of $A$ on a simplex with $n$ vertices gives a refutation of $\Tr(A)$ on one with $n+1$ vertices.
    \end{enumerate}
\end{lemma}

\begin{proof}
    \textup{(1)}
    Choose a team forcing $A^E\to Z$ and omitting $Z$.
    Partition its vertices into $U$ and $W$ according as their singletons force $I$ or $C$.
    A nonempty subteam forces $I$ iff it is contained in $U$, since any subteam forcing $c$ has a singleton forcing $c$.
    It forces $C$ iff it is contained in $W$, by the singleton test for double negation.
    Both parts are nonempty since the team omits $E$.

    The failure of $I\to h$ supplies a nonempty subset of $U$ omitting $h$, so $U$ itself omits $h$ by persistence.
    The failure of $C\to d$ lets us choose an inclusion-minimal nonempty $W'\subseteq W$ omitting $d$.

    At $U\cup W'$ both parts are still present.
    The teams $U$ and $W'$ still witness failure of the two implications in $Z$.
    Thus, $U\cup W'$ omits $Z$ and by persistence forces $A^E\to Z$.
    It must omit $A^E$.

    Among the successors of $U\cup W'$, the teams omitting $E$ are exactly
    $$U'\cup W'\qquad(\varnothing\ne U'\subseteq U).$$
    Indeed, both parts must be present.
    By minimality, no proper subset of $W'$ contains a nonempty subteam omitting $d$.
    Conversely, retaining all of $W'$ ensures failure of $C\to d$.
    These teams form a copy of $\M_U$ via $U'\mapsto U'\cup W'$.
    Give each letter at $U'$ its value at $U'\cup W'$.
    Lemma~\ref{lem:rel} gives $U\fails A$, and $0<|U|<n$ since $W'$ is nonempty.

    \textup{(2)}
    By persistence, $A$ fails at the full team $U$ of the given simplex.
    Adjoin a new vertex $*$.
    Let $c$ hold just at $\{*\}$, let $d$ hold nowhere and let $h$ hold just at the nonempty proper subsets of $U$.
    Then $E$ fails exactly at the teams $U'\cup\{*\}$ with $\varnothing\ne U'\subseteq U$.
    Among these teams, only $U\cup\{*\}$ has a subteam forcing $I$ and omitting $h$.
    Thus, $Z$ fails only at the new root.

    For each letter $p$ of $A$ let $\{*\}$ force $p$ and give every other team $T$ the old value of $p$ at $T\setminus\{*\}$.
    This is persistent even when a team shrinks to $\{*\}$.
    On the copy of $\M_U$ we recover the original valuation.
    Lemma~\ref{lem:rel} gives $U\cup\{*\}\fails A^E$, and the calculation at the unique point omitting $Z$ gives $U\cup\{*\}\fails\Tr(A)$.
\end{proof}

In particular, if $A\notin\Med$, the least number of vertices needed to refute $\Tr(A)$ exceeds that for $A$ by exactly one.
In the following example, ordinary and relativized negation differ at a two-vertex team.

\Needspace{16\baselineskip}
\begin{example}\label{ex:extra}
    Apply part (2) to $A=p\vee\neg p$ on $U=\{a,b\}$ as in Example~\ref{ex:two}.
    The three points in blue omit $E$.
    Removing $*$ from their labels recovers the original simplex.
    Only the circled point omits $Z$.
    \input{pictures/star.tex}
    At $\{b,*\}$ the formula $\neg p$ fails, since $\{*\}$ forces $p$.
    But $(\neg p)^E$ holds there.
    The only successor of $\{b,*\}$ omitting $E$ is $\{b,*\}$ itself, where $p$ is false.
\end{example}

\subsection{An Extension of a Rooted Frame}

We return to the task of refuting $\Tr(A)$ in a good model.
Let $X$ be a frame with root $x_0$.
We shall arrange that $E$ fails on $X$ and at a new root $r$, while $Z$ fails only at $r$.
For this purpose we need two witnesses.
A point $b$ above all of $X$ will force $C$ and omit $d$.
A point $a$ on a separate branch will force $I$ and omit $h$.
Only $r$ should lie below both witnesses.

We can assume representation at $x_0$ in the original model.
After the extension we need representation at every point.
The product lemma suggests placing $X$ in one column of a connected product.
Put a new least point $o$ below $X$ and write $\mathbf{1}\oplus X$ for the resulting order.
Use a two-point chain $\{b<j\}$ for the other factor.
In the column for $b$ we keep a separate point for each $x\in X$.
In the column for $j$ we identify all the pairs $(x,j)$ with a single point $m$.
The two entries in the row for $o$ give the new root and the beginning of the separate branch.

More precisely, form $P_0(X)$ by adjoining seven points $r,w,a,b,m,i,j$ to $X$.
Keep the order on $X$ and add just the following relations and their transitive and reflexive consequences.
\begin{itemize}
    \item
    Put $r$ below $x_0$ and $w$.
    \item
    Put $a,m$ above $w$ and $b,m$ above every $x\in X$.
    \item
    Put $i$ above $a,m$ and $j$ above $b,m$.
\end{itemize}
\Needspace{16\baselineskip}
In the diagram the box stands for all of $X$.
The table defines a map $f:(\mathbf{1}\oplus X)\odot\{b<j\}\to P_0(X)$.
A dash in a heading means that the corresponding coordinate is absent.
There is no point with both coordinates absent.
\phantomsection\label{fig:extension}
\input{pictures/extension.tex}

To use $f$ at $r$, we first need representation at $o$ in the left factor.
The other points of $P_0(X)$ lie in the subframes generated by $x_0$ and $w$.

\subsection{Adjoining a Least Point}

To evaluate an implication at $o$ we need only check the implication at $x_0$ and the local condition at $o$ itself.
We shall reproduce these two tests in the canonical model.

\begin{lemma}\label{lem:below}
    Suppose the root $x_0$ of $(X,v)$ is represented over $K$.
    Under every persistent extension of $v$ to $\mathbf{1}\oplus X$, the new root $o$ is represented over $K$.
\end{lemma}

\begin{proof}
    Enlarge the given finite list $\Gamma$ to include all its subformulas.
    Choose $\sigma$ representing $x_0$ on this list.
    We first describe a region of the canonical model where $\sigma$ reproduces the values at $x_0$.
    Put
    $$b:=\bigvee\{\sigma H\mid H\in\Gamma,\ x_0\fails H\}.$$
    No disjunct belongs to $K$, so $b\notin K$ by DP.
    Every canonical point $t$ omitting $b$ satisfies
    \begin{equation}\label{eq:old}
        t\forces\sigma H\iff x_0\forces H\qquad(H\in\Gamma).
    \end{equation}
    Indeed, the images of the true formulas belong to $K$, and each remaining image implies $b$.

    We want the points omitting a second formula $J$ to play the role of $o$.
    The canonical root must omit $J$.
    Each point omitting $J$ must have a successor forcing $J$ and still omitting $b$, to supply the test at $x_0$.

    Choose $u$ absent from $b$ and put $J:=u\vee(u\to b)$.
    Neither disjunct belongs to $K$, as we see by substituting $\bot$ or $\top$ for $u$, respectively.
    Hence, $J\notin K$ by DP.
    Intuitionistic logic proves $b\to J$ and $(J\to b)\leftrightarrow b$.
    For the nontrivial direction, $J\to b$ implies $u\to b$, hence $J$, and therefore $b$.
    A point omitting $J$ now omits $b$ and so omits $J\to b$.
    This gives the required successor.

    Define $\tau p:=\top$ if $o\forces p$ and $\tau p:=J\wedge\sigma p$ otherwise.
    At a point forcing $J$, the formulas $\tau H$ and $\sigma H$ agree for all $H\in\Gamma$.
    For a listed letter true at $o$, persistence gives $x_0\forces p$ and hence $\sigma p\in K$.
    For other listed letters the factor $J$ is true.
    The agreement extends to compounds by induction since all successors still force $J$.

    We claim that whenever $t$ omits $J$, we have $t\forces\tau H$ iff $o\forces H$ for every $H\in\Gamma$.
    For letters this is the definition of $\tau$.
    The cases of $\bot,\wedge,\vee$ are immediate.
    For $H=P\to Q$ use
    $$o\forces P\to Q\iff(o\forces P\Rightarrow o\forces Q)\ \text{and}\ x_0\forces P\to Q.$$
    If both conditions hold, the induction hypotheses handle all successors of $t$ omitting $J$.
    At successors forcing $J$, use $\sigma(P\to Q)\in K$ and the agreement just proved.

    If the local condition fails, the induction hypotheses give a witness at $t$ itself.
    If the condition at $x_0$ fails, take a successor of $t$ forcing $J$ and omitting $b$.
    By \eqref{eq:old} this successor omits $\sigma(P\to Q)$, hence also $\tau(P\to Q)$.
    By persistence, $t$ omits $\tau(P\to Q)$.
    This proves the claim.

    Since $J\notin K$, we can apply the claim at the canonical root.
    The truth lemma now gives $o\forces H$ iff $\tau H\in K$ for each $H\in\Gamma$.
\end{proof}

\subsection{Representation Above the New Root}

Consider first the part of $P_0(X)$ above $x_0$.
For finite $X$ we shall obtain this subframe as a bounded image of a simplex.
We start with just one extra point above $X$.
We can describe the map by recording the vertices deleted from a team, since this record grows as we pass to successors.

\begin{lemma}\label{lem:greatest}
    Every finite frame $P$ with a root and a greatest point is a bounded image of a simplex on $|P|$ vertices.
\end{lemma}

\begin{proof}
    The one-point case is immediate.
    Otherwise let $r,m$ be the least and greatest points of $P$.
    Take one vertex $v_y$ for each $y\in P\setminus\{r,m\}$ and two more vertices $e_1,e_2$.
    For a team $U$ let
    $$L(U):=\{r\}\cup\{y\in P\setminus\{r,m\}\mid v_y\notin U\}.$$
    As long as both extra vertices remain and $L(U)$ is a chain, set $g(U):=\max L(U)$.
    In all other cases set $g(U):=m$.

    Shrinking $U$ enlarges $L(U)$, and any two incomparable entries remain in the record.
    Thus, $g$ is increasing.
    If $g(U)<y<m$, then $v_y\in U$.
    Deleting $v_y$ adds $y$ above the entire chain and gives image $y$.
    From any $U$ with $g(U)<m$ we can reach $m$ by deleting $e_1$, since $e_2$ keeps the team nonempty.
    This proves boundedness.
    The full team maps to $r$, so $g$ is onto.
\end{proof}

In the subframe above $x_0$, the point $m$ lies above all of $X$.
After applying the lemma to $X\cup\{m\}$, we can obtain $b,i,j$ by adding one vertex.
For infinite $X$ we shall keep track of only the finitely many formulas to be represented.

\begin{lemma}\label{lem:cap}
    For a rooted order $Y$ form $D(Y)$ by adjoining four points $m,b,i,j$.
    Put $m,b$ above every point of $Y$, put $i$ above $m$ and put $j$ above both $m$ and $b$.
    Take only the comparabilities required by these clauses and the order on $Y$.
    Every point of $D(Y)$ is represented over $K$ under every valuation.
\end{lemma}

\begin{proof}
    \textit{Finite $Y$.}
    Choose a bounded surjection $g:\M_V\to Y\cup\{m\}$ by Lemma~\ref{lem:greatest}.
    Add a vertex $*\notin V$.
    Keep $g$ on a copy of $\M_V$ and use the other teams to supply $b,i,j$.
    Define $f:\M_{V\cup\{*\}}\to D(Y)$ by
    \begin{itemize}
        \item
        $f(\{*\}):=i$ and $f(U\cup\{*\}):=g(U)$ for $\varnothing\ne U\subseteq V$,
        \item
        $f(U):=b$ if $g(U)\in Y$ and $f(U):=j$ if $g(U)=m$, for $\varnothing\ne U\subseteq V$.
    \end{itemize}
    On teams without $*$ this is $g$ followed by the map collapsing $Y$ to $b$ and sending $m$ to $j$.
    That map is bounded since $m$ is above every point of $Y$.
    With $*$ present we can lift all moves in $Y\cup\{m\}$ while retaining $*$.
    Keeping only $*$ gives $i$.
    From a label in $Y$, deleting $*$ gives $b$, and after reaching $m$, deleting $*$ gives $j$.
    These are exactly the required successors.
    Thus, $f$ is bounded and onto.
    Pull back the valuation and use Lemmas~\ref{lem:simplices} and~\ref{lem:transfer}(2).

    \textit{Arbitrary $Y$.}
    Fix a valuation on $D(Y)$ and a finite list $\Gamma$ closed under subformulas.
    For each $y\in Y$ record the formulas of $\Gamma$ true at $y$ in the full model on $D(Y)$.
    Put
    $$e(y):=\{H\in\Gamma\mid y\forces H\},\qquad Y':=\{e(y)\mid y\in Y\}.$$
    Ordered by inclusion, $Y'$ is finite and has root $e(y_0)$, where $y_0$ is the root of $Y$.
    Extend $e$ to $D(Y)$ by fixing $m,b,i,j$.
    On $D(Y')$ let each listed letter hold at the records containing it and keep its values at the four added points.
    Make unlisted letters false everywhere.
    The valuation is persistent since the four points lie above every old point in both orders.

    We show by induction on $H\in\Gamma$ that
    $$t\forces H\text{ in }D(Y)\iff e(t)\forces H\text{ in }D(Y').$$
    At the four added points the successors are unchanged.
    At an old point only implication requires care, since inclusion of records may introduce new successors.
    Suppose $y\forces P\to Q$ and $e(y)\subseteq e(z)$.
    Then $P\to Q\in e(z)$, so $z\forces P$ implies $z\forces Q$.
    By induction this is the required local condition at $e(z)$.
    It also holds at the four added successors.
    Conversely, if $y\fails P\to Q$, the image of a witness is still a successor of $e(y)$ by persistence and still a witness by induction.

    The finite case supplies a substitution representing $e(t)$ on $\Gamma$.
    By the equivalence just proved, the same substitution represents $t$ on $\Gamma$.
    Every finite list can be closed under subformulas, which completes the proof.
\end{proof}

\subsection{Representation at the New Root}

The preceding lemma handles both branches above $r$.
We now use the connected product to obtain representation at $r$ itself.

\begin{lemma}\label{lem:P0}
    Give $P_0(X)$ a valuation $v$.
    Suppose $x_0$ is represented over $K$ in the model on $X$ with the restricted valuation.
    Then the entire model on $P_0(X)$ is good over $K$.
\end{lemma}

\begin{proof}
    The subframe generated by $x_0$ is $D(X)$.
    The one generated by $w$ has the form $D(\{w\})$ with $a$ in place of $b$ and $i,j$ interchanged.
    These two subframes cover all points except $r$.
    By Lemma~\ref{lem:cap} every point in either is represented.
    The inclusion of each generated subframe preserves truth.

    \textit{The map to $P_0(X)$.}
    In the table on page~\pageref{fig:extension} the pair $(o,b)$ can reach every entry, so $f[\up(o,b)]=\up r$.
    For the remaining mixed points we read off the images of the successor sets as follows.
    \begin{itemize}
        \item
        At $(o,j)$ the images are $w,m,a,i,j$, exactly the successors of $w$.
        \item
        At $(x,b)$ the images are the points $x'\in X$ with $x'\ge x$, together with $b,m,i,j$.
        These are exactly the successors of $x$ in $P_0(X)$.
        \item
        At $(x,j)$ the images are $m,i,j$, exactly the successors of $m$.
    \end{itemize}
    The last column sends $o$ to $a$ and all of $X$ to $i$.
    The last row preserves the chain $b<j$.
    These restrictions give equality of the successor sets for pure points as well.
    Thus, $f$ is a bounded surjection.

    \textit{The two factors.}
    Pull $v$ back along $f$.
    We want to apply Corollary~\ref{cor:finite} at $(o,b)$.
    For the right factor, the two-vertex simplex maps boundedly onto $\{b<j\}$ by sending its root to $b$ and both singletons to $j$.
    Lemmas~\ref{lem:simplices} and~\ref{lem:transfer}(2) give representation at $b$ under every valuation.

    For the left factor we need a valuation that names $X$ and the old atomic truth sets while retaining representation at $o$.
    Enumerate the letters as $p_0,p_1,\ldots$.
    On $X$ make $p_0$ true everywhere and give $p_{\ell+1}$ the old value of $p_\ell$.
    This is the change of valuation given by the substitution $p_0\mapsto\top$, $p_{\ell+1}\mapsto p_\ell$.
    Hence, $x_0$ remains represented by the hypothesis on $X$.
    At $o$ make all letters false.
    Lemma~\ref{lem:below} gives representation at $o$ under this auxiliary valuation.

    Read the table for a letter $p_\ell$.
    On $X$ the column for $b$ gives the old value of $p_\ell$.
    Each of the other two columns gives a constant value.
    All three sets in the left factor are therefore definable.
    If the set contains $o$, it is the whole factor and we use $\top$.
    Otherwise we conjoin $p_0$ with $p_{\ell+1}$ or with the appropriate truth constant.
    Corollary~\ref{cor:finite} now gives representation at $(o,b)$.
    Lemma~\ref{lem:transfer}(2) transfers it to $r$.
\end{proof}

Only the argument at $r$ used the hypothesis on $x_0$.
In fact, for $t\ne r$ the subframe generated by $t$ validates $\Med$.
To see this, extend any valuation on $\up t$ to $P_0(X)$ by keeping its truth sets unchanged.
They remain upsets.
Apply Lemma~\ref{lem:cap} with $K=\Med$ to whichever of the two branches contains $t$.
The point $t$ is represented over $\Med$ and so forces every member of $\Med$.

\Needspace{10\baselineskip}
\subsection{The Passage to the Preceding Stage}

It remains to choose a valuation on $P_0(X_K)$ that keeps the canonical refutation of $A$ in the part omitting $E$.
The two branches allow us to make $r$ the only point omitting $Z$.

\begin{proposition}\label{prop:T}
    For $K\in\D$, if $\Tr(A)\in K^+$, then $A\in K$.
\end{proposition}

\begin{proof}
    Suppose $A\notin K$.
    Take $X=X_K$ with canonical root $x_0=K$.
    On $P_0(X)$ choose the following valuation $v$.
    \begin{itemize}
        \item
        Put $v(c):=\{b,j\}$, $v(d):=\{j\}$ and $v(h):=\{i\}$.
        \item
        For each letter of $A$ keep its canonical value on $X$ and make it true at every added point except $r$.
        \item
        Make all remaining letters false everywhere.
    \end{itemize}
    These sets are upsets.
    On $X$ the only change to the canonical valuation is to replace letters outside $A$ by $\bot$.
    The root $x_0$ is therefore still represented in the restricted model.
    By Lemma~\ref{lem:P0} the enlarged model is good over $K$.

    The only points forcing $I$ are $a,i$, since they alone have no successor forcing $c$.
    The only points forcing $C$ are $b,j$, since every other point has $i$ as a successor.
    Thus, $b$ is the unique point forcing $C$ and omitting $d$, and $a$ the unique point forcing $I$ and omitting $h$.
    The implication $C\to d$ fails exactly at the predecessors of $b$, including $b$ itself.
    Removing the points forcing $I$ or $C$ leaves exactly $\{r\}\cup X$ as the set omitting $E$.
    Of these points only $r$ lies below $a$.
    Hence, only $r$ omits $Z$.

    In the order induced on $\{r\}\cup X$, the successors of $x_0$ are precisely its old successors.
    With the values of the letters of $A$ unchanged, $x_0$ still refutes $A$ there.
    Lemma~\ref{lem:rel} gives $x_0\fails A^E$ in the enlarged model.
    By persistence, $r\fails A^E$.
    Since only $r$ omits $Z$, it forces $A^E\to Z$ and refutes $\Tr(A)$.
    Lemma~\ref{lem:good} now gives $\Tr(A)\notin K^+$.
\end{proof}

%% file: pictures/star.tex
\begin{center}
    \begin{tikzpicture}[x=1cm,y=.96cm,
        team/.style={fill=white,inner xsep=4pt,inner ysep=2pt},
        blue/.style={team,text=diagramblue}]
        \coordinate (a) at (-3.45,2.3);
        \coordinate (w) at (0,2.3);
        \coordinate (b) at (3.45,2.3);
        \coordinate (aw) at (-2.55,1.15);
        \coordinate (ab) at (0,1.15);
        \coordinate (bw) at (2.55,1.15);
        \coordinate (r) at (0,0);
        \draw[cover] (aw)--(a)--(ab)--(b)--(bw) (aw)--(w)--(bw) (r)--(ab);
        \draw[diagramblue,thick] (aw)--(r)--(bw);
        \node[team] at (a) {$\{a\}$};
        \node[team] at (w) {$\{*\}$};
        \node[team] at (b) {$\{b\}$};
        \node[blue] at (aw) {$\{a,*\}$};
        \node[team] at (ab) {$\{a,b\}$};
        \node[blue] at (bw) {$\{b,*\}$};
        \node[blue,ellipse,draw=diagramblue,inner xsep=3pt,inner ysep=1pt] at (r) {$\{a,b,*\}$};
    \end{tikzpicture}
\end{center}

%% file: pictures/extension.tex
\begin{center}
    \begin{tikzpicture}[x=1.05cm,y=.98cm,
        added/.style={circle,fill=white,draw=black!65,minimum size=16pt,inner sep=1pt}]
        \node[added] (r) at (0,0) {$r$};
        \node[added] (w) at (-1.32,1.1) {$w$};
        \node[accent,minimum width=1.25cm,minimum height=.6cm] (x) at (1.32,1.1) {$X$};
        \node[added] (a) at (-2.64,2.2) {$a$};
        \node[added] (m) at (0,2.2) {$m$};
        \node[added] (b) at (2.64,2.2) {$b$};
        \node[added] (i) at (-1.32,3.3) {$i$};
        \node[added] (j) at (1.32,3.3) {$j$};
        \draw[cover] (r)--(w) (r)--(x) (w)--(a) (w)--(m) (x)--(m) (x)--(b)
            (a)--(i) (m)--(i) (m)--(j) (b)--(j);
        \node at (6.25,1.65) {
            \renewcommand{\arraystretch}{1.38}
            $\begin{array}{c|ccc}
                    f & b & j & {-}\\ \hline
                    o & r & w & a\\
                    x\in X & \textcolor{diagramblue}{x} & m & i\\
                    {-} & b & j & \text{---}
                \end{array}$};
    \end{tikzpicture}
\end{center}

%% file: sections/sec08.tex
Proposition~\ref{prop:T} proves \eqref{eq:reflection}.
It lets us pass from $\Tr(A)$ in $K^+$ to $A$ in $K$.
To prove (III) we need a step in the other direction \textit{within the same logic}.

Fix $B\in\Med$.
We seek a formula $F_B$ with $B$ as a conjunct.
Every $K\in\D$ containing $F_B$ should also contain $\Tr(F_B)$.
For the proof that $F_B\in\Med$ we need the descent argument of Section~\ref{sec:main}.
Given a simplex refuting $F_B$, we must produce a simplex with fewer vertices refuting $\Tr(F_B)$.

\subsection{The Order of Construction}

It is tempting to take $\Tr(F_B)$ as a second conjunct of $F_B$.
This is impossible, since $\Tr(F_B)$ already contains a relativized copy of $F_B$ and is longer than $F_B$.
We shall instead describe the syntax of $F_B$ so that we can evaluate its translation.

How can we describe $F_B$ before we have finished writing it?
We leave one place blank and describe the resulting expression, treating the blank as a single symbol.
We then fill the blank with that description.

More precisely, a \textit{template} is a formula in which an extra symbol $\bullet$ may stand in place of a letter.
It may occur any finite number of times.
For a template $A$ we shall construct an ordinary formula $\Desc_*(A)$ describing its syntax.
For every subformula $t$ of $A$, including $A$ itself, put
$$\bar t:=t[\bullet:=\Desc_*(A)].$$
For example, the template $A=p\to\bullet$ has just three subformulas, $p,\bullet,A$.
Their replacements are $p$, $\Desc_*(A)$ and $p\to\Desc_*(A)$, respectively.
The description itself contains no blank, so the operation stops after this one replacement.

Choose the letters $c,d,h$ of Section~\ref{sec:reflection} outside $B$ and reserve them for the translation.
The templates under consideration will omit these letters, as will their descriptions.
We shall also use two fixed formulas $\Phi$ and $\Omega$ independent of the template.
Put
\begin{equation}\label{eq:req}
    \Req_A:=(\Phi\wedge\Desc_*(A))\to\Omega.
\end{equation}
\Needspace{6\baselineskip}
A refutation supplies a point forcing the description and $\Phi$ but omitting $\Omega$.
We require the following two properties of this construction.
\begin{enumerate}[label=(\alph*)]
    \item
    If a simplex refutes $\Req_A$, a simplex with fewer vertices refutes $\Tr(\bar A)$.
    \item
    If $\Tr(\bar A)\notin K$ for $K\in\D$, then $\Req_A\notin K$.
\end{enumerate}

To see the use of these properties, suppose $\Phi$ and $\Omega$ have been written down.
We can then form the template
\begin{equation}\label{eq:template}
    A:=B\wedge\bigl((\Phi\wedge\bullet)\to\Omega\bigr).
\end{equation}
Filling its one blank gives $F_B:=\bar A=B\wedge\Req_A$.
Since $B\in\Med$, a simplex refuting $F_B$ refutes $\Req_A$, so (a) applies.
If $F_B\in K$, then $\Req_A\in K$ by conjunction elimination, so (b) gives $\Tr(F_B)\in K$ by contraposition.

To evaluate $\bar A$ we proceed in two steps.
First evaluate the description, which treats $\bullet$ as a single symbol.
Then evaluate the template, using the value just obtained wherever $\bullet$ occurs.
For $\Tr(\bar A)$ both evaluations must be relative to $E$.
We now develop the description.
Section~\ref{sec:checks} gives the fixed checks on these evaluations, and Section~\ref{sec:diagonal} proves (a) and (b).

\Needspace{8\baselineskip}
\subsection{Four Colors}\label{sec:colors}

Consider again $p\to\bullet$.
At any point of the model we must refer to three expressions at once, the implication itself and its two immediate subformulas.
We attach three vertices of different colors to the point.
Colors $1,2,3$ stand for the whole implication, its antecedent and its consequent, respectively.
Color $0$ is reserved for the part of the model on which we evaluate formulas.
Write $J:=\{1,2,3\}$ and $\Cols:=\{0,1,2,3\}$.

Two letters $a_1,a_2$ suffice to color the vertices of a simplex.
For $i=0,1,2,3$ let $\beta_i$ be the conjunction of literals corresponding to $00,01,10,11$, respectively.
A digit $0$ means the negated letter and $1$ the letter itself.
For example, $\beta_1=\neg a_1\wedge a_2$.
At a singleton each letter or its negation holds, so there is a unique $i$ such that $\beta_i$ holds.
We call $i$ the \textit{color} of the vertex.

We need to restrict a team to certain colors and evaluate a formula on the remaining vertices.
For $S\subseteq\Cols$ put
\begin{itemize}
    \item
    $\gamma_S:=\neg\neg\bigvee_{i\in S}\beta_i$.
    By the singleton test in Section~\ref{sec:prelim}, this holds iff every vertex of the team has a color in $S$.
    \item
    $\delta_S:=\bigvee_{i\in S}\gamma_{\Cols\setminus\{i\}}$.
    This holds iff at least one color in $S$ is absent.
    \item
    $[S]P:=(\gamma_S\to P)$.
    If no vertex has a color in $S$, this implication is vacuously true.
    Otherwise the team of all vertices whose colors lie in $S$ is the least successor forcing $\gamma_S$.
    By persistence, it suffices to test $P$ there.
\end{itemize}
We may list the colors in a subscript or inside brackets.
For example, $[02]P$ tests $P$ on the part of the team with colors $0$ and $2$.

We shall also need to attach colored vertices to points of an arbitrary rooted frame $X$.
Use the connected product $X\odot\M_V$, where the vertices of $V$ have colors in $J$.
Make $a_1,a_2$ false everywhere on pure $X$.
Then $\beta_0$ holds throughout $X$.
For a pair $(x,U)$ we can treat $x$ as the part of color $0$.

Indeed, a double negation holds at $(x,U)$ iff it holds at both pure successors $x$ and $U$.
One direction is persistence.
For the converse, every mixed successor has a pure successor.
Thus, under the assumption on $x$ and $U$, each successor has a further successor forcing the formula under the double negation.
It follows that $\gamma_S$ holds at the pair iff $0\in S$ and every vertex in $U$ has color in $S$.
To evaluate $[S]P$, retain $x$ iff $0\in S$ and restrict $U$ to the colors in $S$.
Discard any empty part.
The result, when nonempty, is again the least successor forcing $\gamma_S$.
If nothing remains, $[S]P$ holds vacuously.

\subsection{Subformulas and Their Labels}

A position alone identifies neither the subformula nor the operation used to evaluate it.
We need to record both.
For example, $p\to q$ and $q\to p$ are distinct subformulas of $(p\to q)\wedge(q\to p)$, but the same clause for implication applies to both.

Expand all abbreviations in $A$.
Once $A$ is fixed, each distinct subformula $t$ will receive a fresh letter $m_t$, its \textit{mark}.
Repeated occurrences of $t$ use the same mark.
Write $k(t)$ for the triple of subformulas associated with $t$, and $\vec m_{k(t)}$ for the corresponding triple of marks.
$$k(t):=\begin{cases}
    (t,t,t) &\text{if $t$ is a leaf},\\
    (t,u,v) &\text{if $t=u\circ v$}.
\end{cases}$$
Here a leaf is a letter, $\bot$ or $\bullet$.
A vertex of color $i\in J$ whose singleton forces $m_t$ is called a \textit{marker} for $t$ in position $i$.

Three propositional letters, denoted by $\Eq,\Op,\Out$, record relations among markers.
The letter $\Eq$ will hold on triples for three copies of the same subformula.
For a compound $t$ we use $\Op$ on the triple for $k(t)$.
We use $\Out$ on the triple for $k(A)$ to identify the whole template.

To ensure that a refutation supplies markers of every color in $J$, choose a further letter $\fflag$.
We can now specify the consequent of \eqref{eq:req} by putting
$\Omega:=\bigvee_{i\in\Cols}[i]\fflag.$
If a team omits $\Omega$, each color occurs, since an absent color would make its disjunct vacuously true.
Moreover, the full subteam of each color omits $\fflag$.

Each subformula $t$ also has a \textit{label} $\ell(t)$ that specifies the clause for evaluating it.
For a compound this is its outer connective.
For $\bot$ and $\bullet$ the label is the symbol itself.
Most letters can share one label, written $\Ord$.

Consider the color letter $a_1$ used to write the description.
It may also occur in $A$ itself when we expand $\Phi$ in \eqref{eq:template}.
The two evaluations must use the same value for this particular letter.
The same applies to $a_2,\fflag,\Eq,\Op,\Out$ and to the letters used to write the labels themselves.

If we use $k$ letters as bits, we need $6+k$ individual letter labels, three further leaf labels $\bot,\bullet,\Ord$ and three connective labels $\wedge,\vee,\to$.
Thus, $2^k\ge 12+k$ suffices.
For $k=4$ we have equality.
Choose four new letters $b_1,b_2,b_3,b_4$ and put
$$\Bits:=\{a_1,a_2,b_1,b_2,b_3,b_4,\fflag,\Eq,\Op,\Out\}.$$
Each $b\in\Bits$ has label $b$.
All other letters of the template are \textit{ordinary letters} and have label $\Ord$.
The ten letters of $\Bits$ can be fixed before the template is chosen.
The marks $m_t$ are chosen afterwards, distinct from all letters already in use.

\Needspace{12\baselineskip}
In the following table the row gives the values of $b_1,b_2$ and the column those of $b_3,b_4$.
\begin{center}
    \begin{tabular}{@{}c@{\hspace{1.3em}}cccc@{}}
        \toprule
        $b_1 b_2\backslash b_3 b_4$ & $00$ & $01$ & $10$ & $11$\\
        \midrule
        $00$ & $\bot$ & $\wedge$ & $\vee$ & $\to$\\
        $01$ & $\bullet$ & $\Ord$ & $a_1$ & $a_2$\\
        $10$ & $b_1$ & $b_2$ & $b_3$ & $b_4$\\
        $11$ & $\fflag$ & $\Eq$ & $\Op$ & $\Out$\\
        \bottomrule
    \end{tabular}
\end{center}
Let $\Tag_\ell$ be the conjunction of the four literals specified by the entry for $\ell$.
For example, $\Tag_\bullet=\neg b_1\wedge b_2\wedge\neg b_3\wedge\neg b_4$.
The symbol $\bullet$ occurs only in the name of this formula.
A singleton forces exactly one $\Tag_\ell$ because it decides each bit.\footnote{A larger team need not force any tag.
In Example~\ref{ex:two}, take $b_1$ in place of $p$.
The root forces neither $b_1$ nor $\neg b_1$.}

\subsection{The Description}

We now express the requirements on the markers by formulas.
First, for a given mark $p$ we need a singleton of each color in $J$ forcing $p$.
On a nonempty team of color $i$, failure of $\neg p$ supplies such a singleton by persistence.
When $\Omega$ fails, the full subteam of each color omits $\fflag$.
The following formula then rules out $\neg p$ at each such subteam of color $i\in J$.
\begin{equation}\label{eq:N}
    \marktest(p):=\bigwedge_{i\in J}\bigl((\gamma_i\wedge\neg p)\to\fflag\bigr).
\end{equation}

Next we want a relation letter $b\in\{\Eq,\Op,\Out\}$ to hold at a triple with specified marks $\vec p=(p_1,p_2,p_3)$.
Use $\gamma_J$ to exclude color $0$ and $\delta_J$ to allow the loss of any of the three positions.
Put
\begin{equation}\label{eq:relation}
    \Rel_b(\vec p):=\left(\gamma_J\wedge\bigwedge_{i\in J}[i]p_i\right)\to(\delta_J\vee b).
\end{equation}
At a team consisting of one vertex of each color in $J$, each $[i]p_i$ tests just the corresponding singleton.
If these three tests succeed, $\delta_J$ is false and \eqref{eq:relation} requires $b$.

For each label $\ell$ we can now give a formula $P_\ell$ with three formal arguments.
The first argument names the subformula being described.
We require markers for it in all three positions, relate the copies by $\Eq$, and put the label on the first copy.
For a compound we also relate the first copy to its two immediate subformulas by $\Op$.
\begin{equation}\label{eq:pattern}
    \begin{aligned}
        P_\ell(\vec p):={}&\marktest(p_1)\wedge\Rel_{\Eq}(p_1,p_1,p_1)
            \wedge\bigl((\gamma_1\wedge p_1)\to\Tag_\ell\bigr)\\
        &{}\wedge
        \begin{cases}
            \top &\text{if $\ell$ labels a leaf},\\
            \Rel_{\Op}(\vec p) &\text{if $\ell$ is a connective}.
        \end{cases}
    \end{aligned}
\end{equation}
The description of a compound also includes the descriptions of its two immediate subformulas.

\begin{definition}\label{def:description}
    For each subformula $t$ of a template $A$ define
    \begin{equation}\label{eq:description}
        \Desc(t):=
        \begin{cases}
            P_{\ell(t)}(\vec m_{k(t)}) &\text{if $t$ is a leaf},\\
            P_{\ell(t)}(\vec m_{k(t)})\wedge\Desc(u)\wedge\Desc(v)
                &\text{if $t=u\circ v$}.
        \end{cases}
    \end{equation}
    The \textit{description} of $A$ is
    \begin{equation}\label{eq:star}
        \Desc_*(A):=\Desc(A)\wedge\Rel_{\Out}(\vec m_{k(A)}).
    \end{equation}
\end{definition}

Only letters of $\Bits$ and marks occur in $\Desc_*(A)$.
The list of formulas $P_\ell$ is fixed.
As the template grows, we use more instances of those same formulas.

\Needspace{12\baselineskip}
\begin{example}\label{ex:markers}
    Let $A=p\to\bullet$ with $p$ ordinary.
    Its three marks are $m_A,m_p,m_\bullet$.
    In the diagram an entry $t$ in column $i$ stands for a marker of color $i$ for $t$.
    Each row is a triple for $\Eq$.
    The circled entries give $k(A)=(A,p,\bullet)$, a triple for both $\Op$ and $\Out$.
    \input{pictures/markers.tex}
    The first entry in each row has label $\to$, $\Ord$ or $\bullet$, respectively.
    In the larger template $p\to(p\vee\bullet)$ the two occurrences of $p$ would still use just one mark $m_p$.
\end{example}

For (a) we must recover the required triples under an arbitrary valuation on a simplex.
We use only the clauses just imposed on the marks and the failure of the marker disjuncts of $\Omega$.

\begin{lemma}\label{lem:choose}
    Suppose a team in a simplex forces $\Desc_*(A)$ and omits $[i]\fflag$ for each $i\in J$.
    For each subformula $t$ and $i\in J$ we can choose a marker $v_i(t)$ in the team.
    Write $V(t_1,t_2,t_3):=\{v_1(t_1),v_2(t_2),v_3(t_3)\}$.
    The choices satisfy
    \begin{enumerate}
        \item
        $\{v_1(t)\}\forces\Tag_{\ell(t)}$ and $V(t,t,t)\forces\Eq$ for every $t$,
        \item
        $V(k(t))\forces\Op$ for every compound $t$,
        \item
        $V(k(A))\forces\Out$.
    \end{enumerate}
\end{lemma}

\begin{proof}
    For each $i\in J$ take the subteam of all vertices of color $i$.
    It is nonempty and omits $\fflag$, since $[i]\fflag$ fails.
    For every $t$, the description contains $\marktest(m_t)$ as a conjunct.
    By \eqref{eq:N} the subteam cannot force $\neg m_t$.
    Some subteam therefore forces $m_t$, and so does each of its singletons.
    Choose one such vertex for each $(i,t)$ and keep the choices fixed.

    The singleton $\{v_1(t)\}$ forces $\gamma_1\wedge m_t$, so \eqref{eq:pattern} gives $\Tag_{\ell(t)}$ there.
    At each indicated triple, $[i]$ reads the chosen singleton of color $i$ and $\delta_J$ is false.
    The corresponding instance of \eqref{eq:relation} gives $\Eq$, $\Op$ or $\Out$ as required.
\end{proof}

Distinct subformulas need not have distinct markers under the given valuation.
The lemma gives the required relations for the chosen triples.
It places no restriction on which additional triples may satisfy a relation.

%% file: pictures/markers.tex
\begin{center}
    \begin{tikzpicture}[x=2.05cm,y=.64cm,
        labelpoint/.style={draw=diagramblue,ellipse,fill=diagramblue!6,inner ysep=1pt,inner xsep=6pt,text=diagramblue}]
        \foreach \i in {1,2,3}{\node at (\i,3.05) {Color $\i$};}
        \draw[black!38] (.48,2.59)--(3.52,2.59);
        \foreach \row/\formula in {2/A,1/p,0/\bullet}{
            \draw[cover,black!40] (1,\row)--(3,\row);
            \foreach \i in {1,2,3}{\node[fill=white,inner xsep=6pt] at (\i,\row) {$\formula$};}
        }
        \node[labelpoint] at (1,2) {$A$};
        \node[labelpoint] at (2,1) {$p$};
        \node[labelpoint] at (3,0) {$\bullet$};
    \end{tikzpicture}
\end{center}

%% file: sections/sec09.tex
We now construct the formula $\Phi$ in \eqref{eq:req}.
If we gave each subformula a separate letter and wrote an equation for it, the list of equations would depend on $A$.
We need $\Phi$ before $A$ is available.

The markers let us use the same letter for many subformulas.
Think of a table with a row for each point $x$ of a model and a column for each subformula $t$.
To look up the entry for $t$ at $x$, pair $x$ with a marker for $t$.
By changing the marker we can look up a different entry in the same row.

\subsection{The Two Evaluations}\label{sec:records}

In $X\odot\M_V$ call $X$ the \textit{data frame}.
As in Section~\ref{sec:colors}, the vertices in $V$ have colors in $J$ and $a_1,a_2$ are false on pure $X$.
A simplex with all four colors has this form by \eqref{eq:prod}, with the vertices of color $0$ in the first factor.

Suppose for the moment that we have a valuation on $X$ under which we want to evaluate $\Tr(\bar A)$.
The description uses the letters in $\Bits$ and the marks $m_t$.
We need the values of these letters to calculate $\Desc(t)^E$ for every $t$.
From $\Desc(A)^E$ and the final relation in \eqref{eq:star} we get $\Desc_*(A)^E$.
This is the value to use at the blank when calculating $(\bar t)^E$.

Accordingly, take three letters $\regg,\regl,\regu$.
At a pair consisting of $x$ and a single marker for $t$ we want their values to record the following information.
\begin{center}
    \begin{tabular}{@{}cl@{}}
        \toprule
        Letter & Value to be recorded at $x$\\
        \midrule
        $\regu$ & Truth of $m_t$\\
        $\regl$ & Truth of $\Desc(t)^E$\\
        $\regg$ & Truth of $(\bar t)^E$\\
        \bottomrule
    \end{tabular}
\end{center}
The first entry is the value of $m_t$ on the data frame.
It can be false at $x$ even though $m_t$ is true at the marker singleton.

The values of the letters in $\Bits$ present a similar issue.
For example, $a_1$ may be true at $x$ in the original model.
In the product it has to be false throughout pure $X$.
We keep the original value of each $b\in\Bits\cup\{c,d,h\}$ in a separate letter $\widehat b$ on pure $X$.
Another letter $\regk$ supplies the proposed value of $\Desc_*(A)^E$.
We call the hatted letters and $\regk$ the \textit{data letters}.

We use one more letter $\sgl$ to recognize singleton marker teams in the model we shall construct.
All the new letters are distinct and outside $\Bits\cup\{c,d,h\}$.
They can themselves occur as ordinary letters in $A$.
For instance, if $\regg$ occurs in $A$, the column for the leaf $\regg$ will give its value in the evaluation of the template.

\subsection{Equations on the Data Frame}

To express the two evaluations we first write equations using temporary variables.
Consider a triple of markers, one in each position $i\in J$.
Use $G_i,L_i,U_i$ for the values of $\regg,\regl,\regu$ at the pair with the marker in position $i$.
For a data letter $s$ use $d_s$ for its value at the pure data point.
As $x$ varies, each variable denotes an upset of $X$ by persistence.

Let $E_0,Z_0$ be the formulas obtained from $E,Z$ of Section~\ref{sec:reflection} by replacing $c,d,h$ by $d_{\widehat c},d_{\widehat d},d_{\widehat h}$.
We first describe the calculation of $\Desc(t)^E$.
The only formulas needed besides the two immediate descriptions are the patterns in \eqref{eq:pattern} and the final relation in \eqref{eq:star}.
To express the relativization of such a pattern $P(\vec p)$ on $X$, form $P^\dagger$ by the following simultaneous replacements.
\begin{itemize}
    \item
    Replace $\bot$ by $E_0$.
    \item
    Replace each $b\in\Bits$ by $E_0\vee d_{\widehat b}$.
    \item
    Replace each argument $p_i$ by $E_0\vee U_i$.
\end{itemize}
Leave the binary connectives unchanged.
For instance, $(\neg b_j)^\dagger=(E_0\vee d_{\widehat{b_j}})\to E_0$.
In particular, a tag in the description is evaluated relative to $E_0$ just like the other subformulas.

For the calculation of $(\bar t)^E$, the only choices arise at leaves.
For a leaf in the first position with label $\ell$ put
\begin{equation}\label{eq:leaves}
    V_\ell:=
    \begin{cases}
        E_0 &\text{if }\ell=\bot,\\
        d_{\regk} &\text{if }\ell=\bullet,\\
        E_0\vee G_1 &\text{if }\ell=\Ord,\\
        E_0\vee d_{\widehat b} &\text{if }\ell=b\in\Bits.
    \end{cases}
\end{equation}
The equation to be imposed is $G_1\leftrightarrow V_\ell$.
For $\bullet$ we must still verify that $d_{\regk}$ gives the value of the entire description relative to $E_0$.
For an ordinary letter the equation is $G_1\leftrightarrow(E_0\vee G_1)$.
It requires $G_1$ wherever $E_0$ holds.
At all other points the value is free, as it should be for a letter whose valuation we may choose.

\subsection{Keeping the Markers Fixed}\label{sec:fixed}

An equation involving implication must be evaluated at every relevant successor.
For instance, in the triple $(A,p,\bullet)$ of Example~\ref{ex:markers} the equation for $G_1$ uses $G_2\to G_3$.
As we move from $x$ to a successor $y$, we must retain the same markers for $p$ and $\bullet$.

Fix $T=\{v_1,v_2,v_3\}$ with $v_i$ of color $i$.
A successor of $(x,T)$ can discard the data coordinate or delete a marker.
Either move loses a color.
Thus, with $M:=\delta_{\Cols}$, the points omitting $M$ above $(x,T)$ are exactly the pairs $(y,T)$ with $y\ge x$.

\Needspace{8\baselineskip}
For example, let $X$ be the chain $x<y$.
The middle column below shows all successors of $(x,T)$ omitting $M$.
The side columns show the points at which $[0]$ and $[01]$ read their arguments.
\input{pictures/fixed.tex}

We now use Lemma~\ref{lem:rel} a second time.
The first relativization, to $E_0$, evaluates a pattern on the data frame.
The second, to $M$, lets us perform a calculation on that frame from within the product.

For a formula $Y$ in the temporary variables, let $\blk{Y}$ be its relativization to $M$ with the following readings.
\begin{itemize}
    \item
    Read $d_s$ by $[0]s$.
    \item
    Read $G_i,L_i,U_i$ by $[0i]\regg,[0i]\regl,[0i]\regu$, respectively.
\end{itemize}
Thus, $\bot$ becomes $M$ and each variable becomes the disjunction of $M$ with its reading.
For example, $\blk{G_i}=M\vee[0i]\regg$.
Any $P^\dagger$ in $Y$ is expanded before we apply the brackets.
The formulas inserted as readings are left untouched.

\begin{lemma}\label{lem:fixed}
    In $X\odot\M_V$ suppose $a_1,a_2$ are false on pure $X$ and all vertices of $V$ have colors in $J$.
    Let $T$ contain exactly one vertex $v_i$ of each color $i\in J$.
    At $(x,T)$ the formula $\blk{Y}$ has the value of $Y$ at $x$ in the following model on $X$.
    At $y$ give $d_s$ the value of $s$ at pure $y$.
    Give $G_i,L_i,U_i$ the values of $\regg,\regl,\regu$ at $(y,\{v_i\})$, respectively.
    The same conclusion holds for a simplex split into its data and marker vertices.
\end{lemma}

\begin{proof}
    The successors of $(x,T)$ omitting $M$ form a copy of $\up x$ under $(y,T)\mapsto y$.
    At these points $[0]$ reads pure $y$, and $[0i]$ reads $(y,\{v_i\})$, by Section~\ref{sec:colors}.
    Lemma~\ref{lem:rel} with these readings proves the assertion.
    In a simplex every singleton of color $0$ omits both color letters.
    Thus, by persistence, both letters are false on every team of color $0$.
    The decomposition \eqref{eq:prod} therefore satisfies the hypotheses.
\end{proof}

The points we keep \textit{omit} $M$.
They do not force $\neg M$, since deleting just one marker makes $M$ true.

\subsection{The Fixed Formula \texorpdfstring{$\Phi$}{Phi}}

Each equation applies to triples of a particular kind.
For example, $[J]\Eq$ tests for three copies of one subformula by reading $\Eq$ on the markers alone.

For a condition $D$ put $\Flt(D):=\bigl(\bigwedge_{i\in J}[i]\sgl\bigr)\wedge D$.
In the model we construct, $\sgl$ will hold on a pure marker team exactly when it is a singleton.
Thus, when all four colors are present, the three extra conjuncts restrict the check to one marker of each color.
When reading a given refutation on a simplex we need only ensure that the chosen singletons pass the tests.
Including $\neg\neg\sgl$ in $\Phi$ suffices.

\Needspace{12\baselineskip}
For each row of the table and each indicated value of the parameter include the implication
\begin{equation}\label{eq:check}
    \Flt(D)\to\blk{Y}.
\end{equation}
In the last column an equality abbreviates a biconditional, and a list of equations denotes their conjunction.
\begin{center}
    \renewcommand{\arraystretch}{1.17}
    \begin{tabular}{@{}lll@{}}
        \toprule
        Parameter & Condition $D$ & Formula $Y$ on the data frame\\
        \midrule
        $i\in\{2,3\}$ & $[J]\Eq$ & $G_1=G_i,\ L_1=L_i,\ U_1=U_i$\\
        Leaf label $\ell$ & $[1]\Tag_\ell\wedge[J]\Eq$ & $L_1=P_\ell^\dagger,\ G_1=V_\ell$\\
        Connective $\circ$ & $[1]\Tag_\circ\wedge[J]\Op$ &
            $L_1=P_\circ^\dagger\wedge L_2\wedge L_3,\ G_1=G_2\circ G_3$\\
        Output & $[J]\Out$ & $d_{\regk}=L_1\wedge\Rel_{\Out}^\dagger$\\
        \bottomrule
    \end{tabular}
\end{center}

The first row allows a subformula to be read in any of the three positions.
The leaf and connective rows give the recursive clauses for the two evaluations.
The output row identifies the proposed value at the blank with the value of the complete description.

For example, at the triple $(A,p,\bullet)$ in Example~\ref{ex:markers} the connective row requires $G_1\leftrightarrow(G_2\to G_3)$.
At $(\bullet,\bullet,\bullet)$ the leaf row sets $G_1$ equal to $d_{\regk}$ and the first row sets $G_3$ equal to $G_1$.
The third position uses the very same marker for $\bullet$ in the two triples.
Hence, the value used as the consequent of the implication is $d_{\regk}$.
The output row supplies the equation that determines this value.

At the output we intend $G_1$ to give the value of $(\bar A)^E$.
The final test for $\Tr(\bar A)$ is therefore $(G_1\to Z_0)\to Z_0$.
At the output triple this test must fail when all colors are present and the pure data point omits $\fflag$.
We can require this by including the implication
\begin{equation}\label{eq:lastcheck}
    \bigl(\Flt([J]\Out)\wedge\blk{(G_1\to Z_0)\to Z_0}\bigr)\to(M\vee[0]\fflag).
\end{equation}

There are two comparisons of copies, thirteen leaf labels, three connectives and one output row.
Let $\Phi$ be the conjunction of the resulting nineteen implications \eqref{eq:check}, the formula $\neg\neg\sgl$ and \eqref{eq:lastcheck}.
All twenty-one conjuncts are independent of $A$.
After expansion, neither $\Phi$ nor $\Omega$ contains a temporary variable, mark or placeholder.
The letters $c,d,h$ occur in the calculations only through their hatted copies.
Thus, both formulas can be used in \eqref{eq:template} before we choose any marks.

\subsection{The Values Determined by the Equations}

We prove that the equations determine the intended truth sets and that these sets satisfy every equation.
Both calculations take place on the data frame.

Suppose we have upsets $G_t,L_t,U_t$ of $X$ for each distinct subformula $t$ of $A$, and upsets $d_s$ for the data letters.
At a triple $(t_1,t_2,t_3)$ give the temporary variables $G_i,L_i,U_i$ the values $G_{t_i},L_{t_i},U_{t_i}$.
Take the leaf or connective equations at $k(t)$ for each $t$ and the output equation at $k(A)$.
We call these the \textit{equations for $A$}.
An equation holds on $X$ if the two truth sets are equal.
The copy equations hold automatically under this convention.

\begin{lemma}\label{lem:values}
    Let $w$ be a valuation on $X$ satisfying the following conditions.
    \begin{itemize}
        \item
        For each $b\in\Bits\cup\{c,d,h\}$, $w(b)=d_{\widehat b}$.
        \item
        For each subformula $t$ of $A$, $w(m_t)=U_t$.
        \item
        For each ordinary letter $p$ of $A$, $w(p)$ and $G_p$ agree outside $\val{w}{E}$.
    \end{itemize}
    Then the equations for $A$ hold on $X$ iff
    \begin{equation}\label{eq:values}
        L_t=\val{w}{\Desc(t)^E},\qquad
        d_{\regk}=\val{w}{\Desc_*(A)^E},\qquad
        G_t=\val{w}{(\bar t)^E}
    \end{equation}
    for every $t$.
    In that case the truth set of $(G_1\to Z_0)\to Z_0$ at the output triple is $\val{w}{\Tr(\bar A)}$.
\end{lemma}

\begin{proof}
    In the calculation on $X$, $E_0$ and $Z_0$ have the truth sets of $E$ and $Z$ under $w$.
    At $k(t)$ the arguments of $P_{\ell(t)}$ are the marks in $\vec m_{k(t)}$.
    Each is read by the corresponding $U_i$, and each letter $b\in\Bits$ by $d_{\widehat b}$.
    Thus, the replacements defining $P_{\ell(t)}^\dagger$ give precisely the truth set of $P_{\ell(t)}(\vec m_{k(t)})^E$ under $w$.
    The same argument applies to $\Rel_{\Out}^\dagger$ at $k(A)$.

    $(\Rightarrow)$
    First use induction on $t$ for the $L$ equations.
    At a leaf the calculation just made gives $L_t=\val{w}{\Desc(t)^E}$.
    At a compound $t=u\circ v$ the equation intersects the value of the pattern with $L_u$ and $L_v$.
    By induction this is exactly the relativization of \eqref{eq:description}.
    We have proved the first equality of \eqref{eq:values} without using any $G$ equation.
    Applying the output equation to $L_A$ now gives the second equality by \eqref{eq:star}.

    Next use induction on $t$ for the $G$ equations.
    For $\bot$ and $b\in\Bits$ the conclusion follows from \eqref{eq:leaves}.
    For an ordinary letter $p$ the equation and the agreement outside $\val{w}{E}$ give
    $$G_p=\val{w}{E}\cup G_p=\val{w}{E}\cup w(p)=\val{w}{p^E}.$$
    At the blank the equation gives $d_{\regk}$, already identified as $\val{w}{\Desc_*(A)^E}$.
    For $t=u\circ v$ the equation combines the values for $\bar u,\bar v$ by the connective $\circ$.
    For implication, the induction hypotheses identify the two truth sets at every successor, which determines the truth of the implication.

    $(\Leftarrow)$
    Substitute \eqref{eq:values} in the table.
    The $L$ equations and the output equation are \eqref{eq:description} and \eqref{eq:star} relative to $E$.
    The $G$ equations follow by expanding $\bar t$.
    For the ordinary leaf equation use $\val{w}{E}\cup(\val{w}{E}\cup w(p))=\val{w}{E}\cup w(p)$.

    Finally, $G_1$ at $k(A)$ has value $\val{w}{(\bar A)^E}$.
    The assertion about the output test now follows from \eqref{eq:T}.
\end{proof}

%% file: pictures/fixed.tex
\begin{center}
    \begin{tikzpicture}[x=1cm,y=1cm]
        \filldraw[accent] (-.78,-.32) rectangle (.78,1.47);
        \foreach \a/\b in {x/0,y/1.15}{
            \node (d\a) at (-3.05,\b) {$\a$};
            \node[text=diagramblue] (t\a) at (0,\b) {$(\a,T)$};
            \node (p\a) at (3.05,\b) {$(\a,\{v_1\})$};
            \draw[chain] (t\a)--node[above] {$[0]$} (d\a);
            \draw[chain] (t\a)--node[above] {$[01]$} (p\a);
        }
        \foreach \a in {d,t,p}{\draw[chain] (\a x)--(\a y);}
        \node at (-3.05,-.61) {$M$ true};
        \node at (0,-.61) {$M$ false};
        \node at (3.05,-.61) {$M$ true};
    \end{tikzpicture}
\end{center}

%% file: sections/sec10.tex
We prove (a) and (b) of Section~\ref{sec:describe}.
In (a) we read a refutation of $\Tr(\bar A)$ from a given refutation of $\Req_A$ on a simplex.
In (b) we start with a refutation of $\Tr(\bar A)$ and construct a valuation refuting $\Req_A$.

Fix a template $A$ with $\bar A=A[\bullet:=\Desc_*(A)]$ and $\Req_A=(\Phi\wedge\Desc_*(A))\to\Omega$.
Reserve $c,d,h$ for the translation and choose the marks outside $A$, $\Phi$, $\Omega$, $E$ and $Z$.

\subsection{Reading a Refutation on a Simplex}

Failure of $\Req_A$ gives a team containing all four colors.
We shall keep only its vertices of color $0$.
The other vertices will tell us which valuation to use on this smaller simplex.

\begin{lemma}\label{lem:read}
    If $\M_V$ refutes $\Req_A$, some $\M_W$ with $0<|W|\le |V|-3$ refutes $\Tr(\bar A)$.
\end{lemma}

\begin{proof}
    Choose a team forcing $\Phi\wedge\Desc_*(A)$ and omitting $\Omega$.
    Every $[i]\fflag$ fails there, so all four colors occur.
    Let $W$ consist of the vertices of color $0$ in the team and $V'$ of its remaining vertices.
    Then $0<|W|\le |V|-3$.
    By \eqref{eq:prod} the generated subframe is $\M_W\odot\M_{V'}$, and failure of $[0]\fflag$ says that the pure team $W$ omits $\fflag$.

    \textit{Reading the values.}
    Choose the markers $v_i(t)$ of Lemma~\ref{lem:choose}.
    Since $\Phi$ contains $\neg\neg\sgl$, each singleton in the team forces $\sgl$.
    We first use only the marker in position $1$ for each subformula $t$.
    For $S\in\M_W$ put
    \begin{itemize}
        \item
        $S\in G_t$ iff $(S,\{v_1(t)\})\forces\regg$,
        \item
        $S\in L_t$ iff $(S,\{v_1(t)\})\forces\regl$,
        \item
        $S\in U_t$ iff $(S,\{v_1(t)\})\forces\regu$.
    \end{itemize}
    For each data letter $s$ put $d_s:=\{S\in\M_W\mid S\forces s\}$, using pure teams.
    All these sets are upsets by persistence.

    \textit{Verifying the equations.}
    Fix $S\in\M_W$.
    At $(S,V(t,t,t))$ the marker singletons force $\sgl$ and the marker triple forces $\Eq$.
    Hence, $\Flt([J]\Eq)$ holds there.
    Since $\Phi$ persists to this pair, both copy clauses in \eqref{eq:check} apply.
    By Lemma~\ref{lem:fixed}, the readings in positions $2$ and $3$ agree with those in position $1$.
    Thus, all three markers for $t$ give the same upsets.

    Now pair $S$ with $V(k(t))$.
    Each position gives the readings for its own subformula, since we kept the marker choices fixed across triples.
    The first singleton forces $\Tag_{\ell(t)}$ by Lemma~\ref{lem:choose}.
    The triple forces $\Eq$ for a leaf and $\Op$ for a compound.
    At $k(A)$ we also have $\Out$.
    Thus, \eqref{eq:check} and Lemma~\ref{lem:fixed} give the corresponding equations at $S$.
    This works for every $S$, even if additional triples satisfy the relation letters.

    \textit{The valuation on $\M_W$.}
    We can now meet the hypotheses of Lemma~\ref{lem:values}.
    Define a valuation $w$ by
    \begin{itemize}
        \item
        $w(b):=d_{\widehat b}$ for $b\in\Bits\cup\{c,d,h\}$,
        \item
        $w(m_t):=U_t$ for each subformula $t$ of $A$,
        \item
        $w(p):=G_p$ for each ordinary letter $p$ of $A$.
    \end{itemize}
    The three sets of letters are disjoint.
    Make all remaining letters false everywhere.
    For example, we used the given values of $\regg$ at many different pairs to define the sets $G_t$.
    If $\regg$ itself occurs in $A$, its new value on $\M_W$ is just $G_{\regg}$.

    \textit{The output.}
    At $(W,V(k(A)))$ the condition $\Flt([J]\Out)$ holds.
    All four colors occur and $W$ omits $\fflag$, so both $M$ and $[0]\fflag$ fail.
    By \eqref{eq:lastcheck}, $\blk{(G_1\to Z_0)\to Z_0}$ must fail there.
    Lemma~\ref{lem:fixed} transfers the failure of the inner test to $W$.
    Lemma~\ref{lem:values} identifies its truth set with that of $\Tr(\bar A)$ under $w$.
    Hence, $W\fails_w\Tr(\bar A)$.
\end{proof}

\subsection{Building a Refutation on a Product}

For the converse construction we may choose the markers ourselves.
We give each subformula three distinct vertices, one of each marker color.
Every implication in $\Phi$ must hold throughout the product, even at points with several markers of one color.

\begin{lemma}\label{lem:build}
    Suppose $x_0$ is the root of $(X,w)$ and $x_0\fails_w\Tr(\bar A)$.
    Let $N$ be the set of distinct subformulas of $A$ and $V:=J\times N$.
    There is a valuation on $X\odot\M_V$ refuting $\Req_A$ at the root.
    If $x_0$ is represented over $K\in\D$, the product root under this valuation is also represented over $K$.
\end{lemma}

\begin{proof}
    Write $v$ for the new valuation.
    We shall make $\Phi$ and $\Desc_*(A)$ true at the product root.
    At a point $(x,V)$, only the disjunct $[0]\fflag$ of $\Omega$ will be able to hold.
    We give it the original value of $\Tr(\bar A)$ at $x$.
    In defining $v$ we keep $w$ fixed, so every expression $\val{w}{H}$ refers to the original model on $X$.
    Values left unspecified are false.

    \textit{Pure markers.}
    Give vertex $(i,t)$ color $i$ and label $\ell(t)$ using the two color letters and the four letters for the label.
    Make each of these six letters true at a team iff it is true at every vertex of the team.
    Let $m_t$ hold exactly at teams whose vertices all have second coordinate $t$.
    Let $\sgl$ hold just at singleton teams and $\regg,\regl,\regu$ throughout the marker part.
    On a marker team $U$ let $\fflag$ fail iff $U$ contains the entire set $\{i\}\times N$ for some $i\in J$.
    Once true, $\fflag$ stays true as the team shrinks.

    \Needspace{11\baselineskip}
    For $\vec t=(t_1,t_2,t_3)$ write $T(\vec t):=\{(1,t_1),(2,t_2),(3,t_3)\}$.
    To specify a persistent value of a relation letter on a larger team $U$, require that \textit{every} triple $T(\vec t)\subseteq U$ satisfy the indicated condition.
    \begin{center}
        \begin{tabular}{@{}ll@{}}
            \toprule
            Letter & Condition on $\vec t$\\
            \midrule
            $\Eq$ & $\vec t=(t,t,t)$ for some $t\in N$\\
            $\Op$ & $\vec t=k(t)$ for some compound $t\in N$\\
            $\Out$ & $\vec t=k(A)$\\
            \bottomrule
        \end{tabular}
    \end{center}
    A team containing no triple satisfies the universal condition vacuously.
    At a single triple the condition specifies the relation exactly.

    \textit{Pure data.}
    Make both color letters false and $\sgl,\regg,\regl,\regu$ true throughout $X$.
    To preserve the information from $w$, put
    \begin{itemize}
        \item
        $v(\widehat b)\cap X:=w(b)$ for each $b\in\Bits\cup\{c,d,h\}$,
        \item
        $v(\regk)\cap X:=\val{w}{\Desc_*(A)^E}$,
        \item
        $v(\fflag)\cap X:=\val{w}{\Tr(\bar A)}$.
    \end{itemize}

    \textit{Mixed points.}
    At $(x,\{(i,t)\})$ let $\regg,\regl,\regu$ have the values of $(\bar t)^E,\Desc(t)^E,m_t$, respectively, at $x$ under $w$.
    At a pair with more than one marker make every letter false.
    These clauses are persistent.
    At a mixed successor retaining the one marker, persistence follows from the original model.
    If either coordinate is dropped, all three letters hold on the resulting pure part.
    This explains the choice of their pure values.

    \textit{The description.}
    We verify the clauses of $\Desc_*(A)$ at the product root.
    In \eqref{eq:N}--\eqref{eq:pattern}, the conditions $\gamma_i$ for $i\in J$ and $\gamma_J$ exclude all points with a data coordinate.
    A team of color $i$ omitting $\fflag$ must contain $\{i\}\times N$.
    It therefore has a singleton forcing $m_t$ for every $t\in N$.
    It cannot force $\neg m_t$, which verifies \eqref{eq:N}.
    A team of color $1$ forcing $m_t$ is exactly $\{(1,t)\}$, which has the required tag.

    For \eqref{eq:relation}, if a marker color is missing, the consequent holds by $\delta_J$.
    Otherwise, if $[i]m_{t_i}$ holds for all $i\in J$, the part of color $i$ is precisely $\{(i,t_i)\}$.
    The team is then $T(\vec t)$.
    The table of relations gives each required letter, including $\Out$ at $T(k(A))$.
    This proves $\Desc_*(A)$ at the root.

    \Needspace{8\baselineskip}
    \textit{The checks in $\Phi$.}
    Every point has a pure data point or a singleton marker team as a successor.
    Both kinds of points force $\sgl$, so $\neg\neg\sgl$ holds throughout.
    Consider any successor of the root.
    Where $M$ holds, every $\blk{Y}$ holds by Lemma~\ref{lem:rel}, as does the consequent of \eqref{eq:lastcheck}.
    Where $M$ fails, the data coordinate and all three marker colors are present.
    If $\Flt(D)$ also holds, each $[i]\sgl$ holds.
    The part of color $i$ must be a singleton.
    Thus, every remaining check takes place at a pair $(x,T(\vec t))$.

    At such a pair $[1]\Tag_\ell$ holds iff $\ell=\ell(t_1)$.
    The table of relations determines exactly which triples satisfy $[J]\Eq$, $[J]\Op$ and $[J]\Out$.
    The values assigned at $(x,\{(i,t)\})$ are independent of $i$, so the copy equations hold.
    The other equations follow from Lemma~\ref{lem:values} in the reverse direction.
    Indeed, our assignments give \eqref{eq:values} directly, the hatted letters record $w$, and $U_t=w(m_t)$.
    For each ordinary letter $p$, $G_p=\val{w}{p^E}$ agrees with $w(p)$ wherever $E$ fails.
    All the hypotheses of the lemma are therefore satisfied.
    Lemma~\ref{lem:fixed} now gives the required bracketed formulas in \eqref{eq:check}.

    At the output the bracketed test in \eqref{eq:lastcheck} has exactly the value of $\Tr(\bar A)$ at $x$ under $w$.
    This is the new value of $[0]\fflag$.
    Hence, \eqref{eq:lastcheck} holds as well, completing the verification of $\Phi$.

    \textit{Failure of $\Omega$.}
    At $(x,V)$ every $[i]\fflag$ for $i\in J$ fails, since $\{i\}\times N$ is present.
    Thus, $(x,V)\forces_v\Omega$ iff $x\forces_w\Tr(\bar A)$.
    In particular, the root $(x_0,V)$ omits $\Omega$.
    Since it forces $\Phi\wedge\Desc_*(A)$, it refutes $\Req_A$.

    \textit{Representation.}
    Suppose $x_0$ is represented over $K$ under $w$.
    Every pure data value under $v$ is defined by a formula in $(X,w)$, possibly a truth constant.
    Fix a marker team $U$ and a letter $p$.
    If $U=\{(i,t)\}$ and $p\in\{\regg,\regl,\regu\}$, the set of $x$ with $(x,U)\forces_v p$ is defined by the corresponding formula $(\bar t)^E,\Desc(t)^E$ or $m_t$.
    In every other case the set is empty.
    Lemma~\ref{lem:simplices} gives representation at the root of the finite simplex $\M_V$ under every valuation.
    Corollary~\ref{cor:finite} therefore gives representation at $(x_0,V)$.
\end{proof}

For (b), representation at the product root alone suffices, since that point forces every member of $K$.

\begin{corollary}\label{cor:build}
    For every $K\in\D$, $\Tr(\bar A)\notin K$ implies $\Req_A\notin K$.
\end{corollary}

\begin{proof}
    Apply Lemma~\ref{lem:build} to the canonical model on $X_K$.
    Its root is represented over $K$ and refutes $\Tr(\bar A)$ by the truth lemma.
    The product root refutes $\Req_A$ and forces every member of $K$.
\end{proof}

\Needspace{15\baselineskip}
We return to Example~\ref{ex:markers} to illustrate the role of the hatted letters in these two constructions.

\begin{example}\label{ex:eleven}
    Take $A=p\to\bullet$.
    On $\M_{\{a,b\}}$ let $p,a_2$ hold everywhere, $c$ just at $\{b\}$, and all other letters nowhere.
    The singleton $\{a\}$ forces $I$ and omits $h$.
    The singleton $\{b\}$ forces $C$ and omits $d$.
    Thus, $E$ and $Z$ hold at both singletons and fail at the root.

    The order induced by the points omitting $E$ consists of the root alone.
    In this one-point model the color bits are $01$, so $\gamma_1$ holds.
    Also $\neg m_A$ holds and $\fflag$ fails.
    The conjunct $(\gamma_1\wedge\neg m_A)\to\fflag$ of $\marktest(m_A)$ therefore fails, and so does $\Desc_*(A)$.
    Since $p$ holds, $\bar A=p\to\Desc_*(A)$ fails there.
    Lemma~\ref{lem:rel} gives failure of $(\bar A)^E$ at the original root.
    This is the unique point omitting $Z$, so it refutes $\Tr(\bar A)$.

    Lemma~\ref{lem:build} adds three marker vertices for each of the three subformulas.
    By \eqref{eq:prod} the resulting simplex has $2+3\cdot3=11$ vertices and refutes $\Req_A$.
    Both old vertices now have color $0$.
    But $\widehat a_1,\widehat a_2$ retain the bits $01$, so the valuation in Lemma~\ref{lem:read} restores the original color on the two old vertices.
\end{example}

\Needspace{27\baselineskip}
\subsection{One Formula for All Stages}

For the template in \eqref{eq:template}, Lemma~\ref{lem:read} will give descent in the size of a simplex.
Corollary~\ref{cor:build} will give the passage from one logic to its predecessor.

\begin{proposition}\label{prop:diagonal}
    For each $B\in\Med$ there is a formula $F_B\in\Med$ with $B$ as a conjunct such that
    $$F_B\in K^+\iff F_B\in K\qquad(K\in\D).$$
\end{proposition}

\begin{proof}
    Choose $c,d,h$ and all the letters used to write $\Phi$ and $\Omega$ outside $B$.
    Form $A:=B\wedge((\Phi\wedge\bullet)\to\Omega)$.
    Only now choose the marks for the distinct subformulas of $A$.
    Form $\Desc_*(A)$ by \eqref{eq:description} and \eqref{eq:star} and put
    $$F_B:=A[\bullet:=\Desc_*(A)]=B\wedge\Req_A.$$
    Each node of the finite syntax tree of $A$ contributes one instance of \eqref{eq:pattern}, and \eqref{eq:star} adds the output relation.
    A single replacement of $\bullet$ completes the formula.

    Suppose $F_B\notin\Med$ and choose a refuting simplex with the fewest vertices.
    Since $B\in\Med$, this simplex refutes the other conjunct $\Req_A$.
    By Lemma~\ref{lem:read} a smaller simplex refutes $\Tr(\bar A)=\Tr(F_B)$.
    By Lemma~\ref{lem:shrink}(1) a still smaller simplex refutes $F_B$, contradicting minimality.

    Fix $K\in\D$.
    By Lemma~\ref{lem:good}, $K^+\in\D$, so we can apply Corollary~\ref{cor:build} to $K^+$ itself.
    We obtain
    \begin{align*}
        F_B\in K^+
        &\ \Longrightarrow\ \Req_A\in K^+ &&\text{by conjunction elimination}\\
        &\ \Longrightarrow\ \Tr(F_B)\in K^+ &&\text{by Corollary~\ref{cor:build}, contrapositively}\\
        &\ \Longrightarrow\ F_B\in K &&\text{by Proposition~\ref{prop:T}.}
    \end{align*}
    The converse follows from $K\subseteq K^+$.
\end{proof}

This proves (III) and completes the proofs of Theorems~\ref{thm:main} and~\ref{thm:extension}.
Take $B_*$ from Corollary~\ref{cor:separator} and write $F:=F_{B_*}$.
Then $F\in\Med\setminus H_*$.
By Section~\ref{sec:prelim}, both $H_*$ and $\Med$ satisfy Friedman's four conditions.
Both are closed under substitution and omit $\bot$, so both omit every propositional letter.
They disagree even on an implication, since $\top\to F$ belongs to $\Med$ and is absent from $H_*$.

%% file: sections/sec11.tex
The translation $\Tr$ lets us recover $K$ from $K^+$ even after adding certain axioms to $K^+$.
We prove this first and then examine finite tests for admissibility and finite countermodels.

\subsection{Recovering a Logic from an Extension}\label{sec:recover}

Proposition~\ref{prop:T} gives $\Tr(A)\in K^+\Rightarrow A\in K$.
For the converse, we show that $A\in K$ puts $\Tr(A)$ in $\Adm(K)$ itself.
Recall that $\Tr(A)=(A^E\to Z)\to Z$, with $I=\neg c$, $C=\neg\neg c$, $E=I\vee C\vee(C\to d)$ and $Z=E\vee(I\to h)$.

\Needspace{16\baselineskip}
\begin{lemma}\label{lem:forwardT}
    If $K\in\D$ and $A\in K$, then $\Tr(A)\in\Adm(K)$.
\end{lemma}

\begin{proof}
    Suppose a substitution $\sigma$ takes $A^E\to Z$ into $K$ and $Z$ outside $K$.
    We shall use the two restrictions of the canonical root to construct a counterexample to a substitution instance of $A$.

    Since $\sigma Z$ fails at the canonical root, both $\sigma I\to\sigma h$ and $\sigma C\to\sigma d$ fail there.
    Consequently, $s:=K[\sigma I]$ and $t_0:=K[\sigma C]$ are available.
    By \eqref{eq:read}, $s\fails\sigma h$ and $t_0\fails\sigma d$.
    Choose $t\ge t_0$ maximal among the prime theories omitting $\sigma d$.
    Such a $t$ exists by Zorn's lemma, since a nonempty chain of these theories has a prime union still omitting $\sigma d$.
    Maximality ensures that every strict successor of $t$ forces $\sigma d$.

    \textit{Transferring the premise.}
    On $(\up s)\odot(\up t_0)$ keep the canonical valuation on the pure parts and make all letters false at pairs.
    Apply Lemma~\ref{lem:restrictions} with $D=\sigma c$.
    The inverse image of this valuation along $\rho$ is defined on $X_K$ by
    $$\lambda p:=(\sigma I\wedge p)\vee(\sigma C\wedge p).$$
    Indeed, a point with both restrictions available forces neither $\sigma I$ nor $\sigma C$.
    A point with just one available restriction equals that restriction and forces the corresponding negation.

    Since $\sigma(A^E\to Z)\in K$, substitution gives $\lambda\sigma(A^E\to Z)\in K$.
    By the truth lemma, this formula holds throughout the canonical model.
    Lemma~\ref{lem:transfer} and surjectivity of $\rho$ therefore give $\sigma(A^E\to Z)$ throughout the product.
    Restrict to the subframe generated by $(s,t)$, namely $(\up s)\odot(\up t)$.

    \textit{Fixing the second coordinate.}
    Every pure point on the left forces $\sigma I$ and every pure point on the right forces $\sigma C$.
    Each pair has both kinds of successors and therefore forces neither formula.
    The successors of $(u,v)$ forcing $\sigma C$ are precisely the pure points $v'\ge v$ on the right.
    It follows that
    $$(u,v)\fails\sigma E\iff\exists v'\ge v\,(v'\fails\sigma d)\iff v=t,$$
    where the last equivalence uses $v\ge t$ and maximality of $t$.
    In particular, $(s,t)$ omits $\sigma E$.
    Its pure successor $s$ forces $\sigma I$ and omits $\sigma h$, so $(s,t)$ also omits $\sigma Z$.
    The transferred premise now gives $(s,t)\fails\sigma(A^E)$.

    \textit{Recovering a substitution on the first factor.}
    The points omitting $\sigma E$ are exactly the pairs $(u,t)$ with $u\ge s$.
    To use this copy of $\up s$, we need to express the value of $\sigma p$ at $(u,t)$ by a formula at $u$.
    The product valuation has the form \eqref{eq:mixed} with empty lists.
    Hence, Lemma~\ref{lem:rectangles} represents the mixed truth set of $\sigma p$ as a finite union of rectangles.
    Keep those rectangles whose right sides contain $t$.
    Let $\tau p$ be the disjunction of the formulas defining their left sides.
    Then
    $$(u,t)\forces\sigma p\iff u\forces\tau p\qquad(u\ge s).$$
    Make this choice for each letter of $A$ and extend it to a substitution $\tau$.

    In $\sigma(A^E)$ each letter $p$ of $A$ was replaced by $\sigma E\vee\sigma p$ and $\bot$ by $\sigma E$.
    Lemma~\ref{lem:rel} with readings $\sigma p$ therefore applies under the isomorphism $(u,t)\mapsto u$.
    By Lemma~\ref{lem:transfer}(1), the failure at $(s,t)$ gives $s\fails\tau A$ in the canonical model.
    This contradicts $\tau A\in K$.
\end{proof}

Combining the lemma with Proposition~\ref{prop:T}, we obtain $A\in K$ iff $\Tr(A)\in K^+$.
Which direction of this equivalence could fail if we added axioms to $K^+$?
If $A\in K$, then $\Tr(A)$ remains a theorem of every extension of $K^+$.
The converse could fail if $\Tr(A)$ became a theorem for some $A\notin K$.

For each such $A$, the proof of Proposition~\ref{prop:T} gives a model on $P_0(X_K)$ that refutes $\Tr(A)$ and satisfies every theorem of $K^+$.
It therefore suffices to add axioms valid on this frame.
We shall find a single family of such axioms that works for every $K\in\D$.

For a finite nonempty set $V$ take the ordinary product $\M_V\times\M_{\{0,1\}}$.
Its points are pairs $(U,C)$ ordered coordinatewise.
Think of $U\times C$ as a rectangle with row set $U$ and column set $C$.
Passing to a successor, we may shrink either or both sets, keeping each nonempty.
Let $\Rect$ be the logic of all these frames.
Fixing $C=\{0\}$ gives a generated copy of $\M_V$, so $\Rect\subseteq\Med$.

\begin{lemma}\label{lem:columns}
    For every rooted frame $X$, the frame $P_0(X)$ validates $\Rect$.
\end{lemma}

\begin{proof}
    \textit{Finite $X$.}
    We shall map a two-column frame boundedly onto the frame on page~\pageref{fig:extension}.
    The set of omitted rows will record a chain in $X$, as in Lemma~\ref{lem:greatest}.
    Two extra rows $\alpha,\beta$ allow us to reach the other branch and the common point $m$.

    \Needspace{12\baselineskip}
    Take $V:=X\sqcup\{\alpha,\beta\}$ and put $O:=V\setminus U$ at the point $(U,C)$.
    In the third row of the table, $L$ ranges over the nonempty chains in $X$.
    The entry is the image of $(U,C)$ in $P_0(X)$.
    $$\begin{array}{cccc}
        \toprule
        O & C=\{0\} & C=\{1\} & C=\{0,1\}\\
        \midrule
        \varnothing & a & b & r\\
        \{\alpha\} & a & j & w\\
        L & i & b & \max L\\
        \text{otherwise} & i & j & m\\
        \bottomrule
    \end{array}$$
    Removing a column moves up in the target order.
    Removing rows enlarges $O$, and enlarging a chain can only increase its maximum.
    The last row applies if $\beta\in O$, if $\alpha\in O$ and $O\cap X\ne\varnothing$, or if $O$ contains two incomparable points of $X$.
    Each condition persists as $O$ grows.
    The table therefore defines an increasing map.

    To verify boundedness, consider first a point labelled $x=\max L$.
    Omitting a further row $y>x$ gives $y$.
    Omitting $\beta$ gives $m$ while $\alpha$ keeps the row set nonempty.
    Keeping just one column gives $i$ or $b$, and from $b$ omitting $\alpha$ gives $j$.
    These are all the successors of $x$.

    At $w$, omitting an element of $X$ gives $m$, and the single columns give $a,j$.
    At $m$ they give $i,j$.
    From $a$ one reaches $i$ by omitting an element of $X$, and from $b$ one reaches $j$ by omitting $\alpha$.
    The points $i,j$ are maximal.
    Finally, the full rectangle reaches every label, using $O=\{x\}$ for each $x\in X$.
    This proves boundedness and surjectivity.
    The finite case now follows by Lemma~\ref{lem:transfer}(2).

    \textit{Arbitrary $X$.}
    Suppose a formula fails in a model on $P_0(X)$.
    For each $x\in X$ record its true subformulas of the given formula, evaluated in the whole model.
    As in Lemma~\ref{lem:cap}, order the resulting finite set $X'$ of records by inclusion.
    Keep the original values of the listed letters at the seven added points.
    On $X'$ let each listed letter hold at the records containing it.
    Make unlisted letters false everywhere.

    Each old point still has $b,m,i,j$ as its external successors, and only $r$ lies below $X$ among the added points.
    Thus, the valuation is persistent and the induction in Lemma~\ref{lem:cap} applies on $X$.
    The six added points other than $r$ have unchanged successors.
    At $r$ every witness in $X$ gives a witness in $X'$ by taking its record.
    Conversely, every record has a representative in $X$, so the induction for implication works in both directions.
    Thus, the formula still fails on $P_0(X')$.
    The finite case excludes it from $\Rect$.
\end{proof}

Write $L\vee J$ for the least intermediate logic containing $L\cup J$.
It suffices to close the union under modus ponens.
Indeed, a substitution can be applied to the entire derivation, and both logics are closed under substitution.

\begin{proposition}\label{prop:recover}
    For every $K\in\D$ and every formula $A$,
    $$A\in K\iff\Tr(A)\in K^+\iff\Tr(A)\in K^+\vee\Rect.$$
\end{proposition}

\begin{proof}
    The forward implications follow from Lemma~\ref{lem:forwardT} and inclusion.
    If $A\notin K$, the model on $P_0(X_K)$ in Proposition~\ref{prop:T} refutes $\Tr(A)$.
    Every point forces $K^+$ under the chosen valuation by Lemma~\ref{lem:good}.
    Every point also forces $\Rect$ by Lemma~\ref{lem:columns}.
    Since truth at a point is closed under modus ponens, every point forces the join.
    Hence, $\Tr(A)\notin K^+\vee\Rect$.
\end{proof}

Every structurally complete intermediate logic $H$ with DP belongs to $\D$ by Lemma~\ref{lem:su} and satisfies $H=H^+$.
We can therefore recover $H$ from $H\vee\Rect$.
In particular, $H_*\vee\Rect\subsetneq\Med$.
Both logics in the join are contained in $\Med$.
Since $F\notin H_*$, Proposition~\ref{prop:recover} excludes $\Tr(F)$ from the join.
Since $F\in\Med$, Lemma~\ref{lem:shrink}(1) puts $\Tr(F)$ in $\Med$.

\subsection{Successive Tests for Admissibility}

Structural completeness imposes one requirement \eqref{eq:sc} for each pair $P,Q$.
Consider a test involving just one such pair and a finite list of formulas.
We allow the logic to change so long as it agrees with the original logic on the list and satisfies \eqref{eq:sc} for the pair.

To iterate the test, give $\mathcal P(\Lang)$ the topology in which a basic neighborhood of $L$ specifies agreement with $L$ on a finite list.
Write $[P]:=\{L\subseteq\Lang\mid P\in L\}$ and put
$$O_{P,Q}:=[P\to Q]\cup\bigcup_\sigma\bigl([\sigma P]\setminus[\sigma Q]\bigr).$$
An intermediate logic belongs to $O_{P,Q}$ iff it satisfies \eqref{eq:sc} for the pair $P,Q$.
Either $P\to Q$ is a theorem, or a substitution witnesses failure of admissibility.

Let $\mathcal K_0$ be the class of intermediate logics contained in $\Med$ and having DP.
This class is closed, since a violation of any defining condition is witnessed by finitely many membership decisions.
Define
\begin{itemize}
    \item
    $\mathcal K_{n+1}:=\bigcap_{P,Q}\overline{\mathcal K_n\cap O_{P,Q}}$ for each $n<\omega$,
    \item
    $\mathcal K_\omega:=\bigcap_{n<\omega}\mathcal K_n$.
\end{itemize}
Thus, $L\in\mathcal K_{n+1}$ iff for each pair $P,Q$ and finite $\Gamma\subseteq\Lang$ there is a $K\in\mathcal K_n\cap O_{P,Q}$ with $K\cap\Gamma=L\cap\Gamma$.
The choice of $K$ may depend on both the pair and the list.
Since each $\mathcal K_n$ is closed, the classes decrease with $n$.

\begin{corollary}\label{cor:tests}
    Both $\Med$ and $H_*$ belong to $\mathcal K_\omega$.
    In particular, $\mathcal K_\omega\ne\{\Med\}$.
\end{corollary}

\begin{proof}
    Both logics belong to $\mathcal K_0$ and, by structural completeness, to every $O_{P,Q}$.
    At every step each logic can serve as its own witness for every pair and list.
    They disagree on $F$.
\end{proof}

\subsection{Finite Frames}

We now turn from finite lists of formulas to finite frames.
For an intermediate logic $L$ let $J(L)$ consist of the formulas valid on all finite frames validating $L$.
We always have $L\subseteq J(L)$.
Equality means that every formula outside $L$ has a refutation on a finite frame validating $L$.
This is the \textit{finite model property}.

For this purpose we make a new choice of logic below $\Med$.
Let $H_{\max}$ be maximal among the members of $\D$ extending $K_0$ and omitting $F$.
There is at least one such member, since $K_0$ omits the conjunct $B_*$ of $F$.
As in Section~\ref{sec:main}, the conditions pass to unions of nonempty chains.
Zorn's lemma therefore gives $H_{\max}$.
By Lemma~\ref{lem:good} and Proposition~\ref{prop:diagonal}, $H_{\max}^+$ is a member of the same class and contains $H_{\max}$.
Maximality gives $H_{\max}=H_{\max}^+$, so this logic too is structurally complete.

The advantage of maximality is that we need to test only one formula.
If $J(H_{\max})$ belongs to $\D$ and still omits $F$, then it cannot be a proper extension of $H_{\max}$.

\begin{proposition}\label{prop:finite}
    The logic $H_{\max}$ has the finite model property iff some finite frame validating $H_{\max}$ refutes $F$.
\end{proposition}

\begin{proof}
    We first show $J(L)\in\D$ for every structurally complete $L\in\D$.
    On any frame validating $L$, each point under every valuation forces all of $\Adm(L)$, since $\Adm(L)\subseteq L$.
    The proof of Lemma~\ref{lem:good} now gives representation over $L$ at each point.

    Let $X,Y$ be finite frames validating $L$ and give $X\odot Y$ any valuation.
    Every pure point forces $L$.
    To handle a mixed point, give $X$ an auxiliary valuation naming every upset by a letter.
    All sections of the mixed atomic truth sets are then definable on $X$.
    Since every point of both factors is represented under every valuation, Corollary~\ref{cor:finite} gives representation at the mixed point.
    Hence, every point of the product forces $L$.
    The product is finite and its valuation was arbitrary, so the class of finite frames validating $L$ is closed under $\odot$.
    The argument of Section~\ref{sec:start} gives DP for $J(L)$.

    Every simplex is finite and validates $L$ by Lemma~\ref{lem:simplices}.
    Thus, $L\subseteq J(L)\subseteq\Med$.
    As a logic of frames $J(L)$ is closed under substitution and modus ponens, and it inherits the strong union axiom from $L$.
    This proves $J(L)\in\D$.

    Apply this result to $H_{\max}$.
    A finite frame validating $H_{\max}$ and refuting $F$ puts $F$ outside $J(H_{\max})$.
    Maximality then gives $J(H_{\max})=H_{\max}$.
    Conversely, this equality implies $F\notin J(H_{\max})$ because $F\notin H_{\max}$.
    The definition of $J$ supplies the required frame.
\end{proof}

\subsection{A Pair of Elements in the Free Algebra}

We give an algebraic version of the last proposition.
A finite refutation of $F$ amounts to separating two particular elements by a homomorphism with finite image.
The image algebra must validate every theorem under every evaluation, whereas a single evaluation suffices to refute $F$.

A \textit{Heyting algebra} is a bounded distributive lattice in which $a\to b$ is the greatest $c$ such that $a\wedge c\le b$.
An evaluation assigns elements to letters and interprets the connectives by the algebra operations and $\bot$ by $0$.
The algebra \textit{validates} a logic if every evaluation sends every theorem to $1$.

For an intermediate logic $L$ put $P\equiv_L Q$ iff $(P\leftrightarrow Q)\in L$.
Write $[P]_L$ for the class of $P$ and let $\mathbf F_L$ be the algebra of these classes, with operations induced by the connectives.
The intuitionistic laws for the connectives make $\equiv_L$ a congruence and give a bounded distributive lattice under the order
$$[P]_L\le[Q]_L\iff P\to Q\in L.$$
The equivalence of $(P\wedge Q)\to R$ and $Q\to(P\to R)$ gives the defining property of implication.
Thus, $\mathbf F_L$ is a Heyting algebra.
It validates $L$, since representatives of the values of the letters define a substitution and $L$ is closed under substitution.

Every evaluation in an algebra validating $L$ factors through $\mathbf F_L$.
Indeed, $L$-equivalent formulas receive equal values, so sending $[P]_L$ to the value of $P$ is well defined.
The resulting homomorphism is uniquely determined by the values of the letters.
This is the defining property of the countably generated \textit{free algebra} for $L$.
Every homomorphic image of $\mathbf F_L$ also validates $L$, since values of letters in the image can be lifted to preimages.

We recall the finite correspondence between frames and Heyting algebras in the form needed for $J(L)$.

\begin{lemma}\label{lem:finitealg}
    A formula belongs to $J(L)$ iff it has value $1$ under every evaluation in every finite Heyting algebra validating $L$.
\end{lemma}

\begin{proof}
    The upsets of a finite frame $X$ form a finite Heyting algebra.
    Meet and join are intersection and union, and
    $$U\to V=\{x\in X\mid\up x\cap U\subseteq V\}.$$
    This is the largest upset whose intersection with $U$ lies in $V$.
    Evaluations in this algebra are exactly Kripke valuations, and value $1$ means truth throughout $X$.

    Conversely, let $H$ be a finite nontrivial Heyting algebra.
    A \textit{filter} is an upset containing $1$ and closed under meets.
    It is \textit{prime} if it is proper and contains $a$ or $b$ whenever it contains $a\vee b$.
    Order the prime filters of $H$ by inclusion.
    The map $a\mapsto\{P\mid a\in P\}$ takes values in the upsets of this order and preserves bounds, meets and joins.

    To show that the map reflects order, suppose $a\nleq b$.
    The filter generated by $a$ omits $b$.
    By finiteness choose a filter $P$ maximal among those containing $a$ and omitting $b$.
    If $s,t\notin P$, adjoining either one to $P$ puts $b$ in the resulting filter.
    Thus, there are $p,q\in P$ with $p\wedge s\le b$ and $q\wedge t\le b$.
    By distributivity, $(p\wedge q)\wedge(s\vee t)\le b$.
    If $s\vee t\in P$, this would put $b$ in $P$.
    Hence, $P$ is prime and separates $a$ from $b$.

    For any prime filter $P$, finiteness gives $\bigwedge P\in P$.
    A prime filter contains $\bigwedge P$ iff it contains $P$ as a subset.
    Thus, the image of $\bigwedge P$ is the principal upset of $P$.
    Every upset is a finite union of principal upsets, so the map is onto.
    This lattice isomorphism preserves implication by its defining order property.
    The one-element algebra refutes no formula and can be omitted.
\end{proof}

Since $H_{\max}\subseteq\Med$, the map $[P]_{H_{\max}}\mapsto[P]_{\Med}$ is a well-defined surjective homomorphism.
It identifies the following two elements.

\begin{corollary}\label{cor:algebra}
    The elements $[F]_{H_{\max}}$ and $[\top]_{H_{\max}}$ are distinct but have the same image in $\mathbf F_{\Med}$ under the natural map.
    There is a homomorphism from $\mathbf F_{H_{\max}}$ with finite image separating them iff $H_{\max}$ has the finite model property.
\end{corollary}

\begin{proof}
    The first assertion follows from $F\in\Med\setminus H_{\max}$.
    A homomorphism separating the two elements gives an evaluation refuting $F$ in its image, which validates $H_{\max}$.
    Conversely, an evaluation refuting $F$ in a finite algebra validating $H_{\max}$ factors through a homomorphism with finite image that separates the two classes.
    By Lemma~\ref{lem:finitealg}, such an evaluation exists iff $F\notin J(H_{\max})$.
    Now apply Proposition~\ref{prop:finite}.
\end{proof}

For this maximal choice of logic, a single finite refutation of $F$ on a frame validating $H_{\max}$ would therefore suffice.
The argument leaves the existence of such a refutation open.